\documentclass[11pt,a4paper]{amsart}

\usepackage[margin=2.3cm]{geometry}
\usepackage{amsmath,amssymb,amsthm,mathtools}
\usepackage{enumitem}
\usepackage[T1]{fontenc}
\usepackage[utf8]{inputenc}
\usepackage{lmodern}
\usepackage[expansion=false]{microtype}
\usepackage{booktabs}
\usepackage[dvipsnames]{xcolor}
\usepackage[numbers,sort&compress]{natbib}
\usepackage{hyperref}

\hypersetup{
  colorlinks=true,
  linkcolor=NavyBlue,
  citecolor=NavyBlue,
  urlcolor=NavyBlue,
  pdftitle={Step-reinforced random walks with two interacting elephants},
  pdfauthor={Rafik Aguech, Philippe Marchal}
}

\theoremstyle{plain}
\newtheorem{theorem}{Theorem}[section]

\newtheorem{lemma}[theorem]{Lemma}

\theoremstyle{definition}

\theoremstyle{remark}
\newtheorem{remark}[theorem]{Remark}

\newcommand{\R}{\mathbb{R}}
\newcommand{\Z}{\mathbb{Z}}

\newcommand{\C}{\mathbb{C}}
\newcommand{\E}{\mathbb{E}}
\newcommand{\Pbb}{\mathbb{P}}
\newcommand{\F}{\mathcal{F}}
\newcommand{\G}{\mathcal{G}}
\newcommand{\ind}{\mathbf{1}}
\newcommand{\as}{\mathrm{a.s.}}
\newcommand{\law}{\xrightarrow{\mathrm{d}}}
\newcommand{\asconv}{\xrightarrow{\mathrm{a.s.}}}
\newcommand{\prob}{\xrightarrow{\mathbb{P}}}

\DeclareMathOperator{\Var}{Var}
\DeclareMathOperator{\Cov}{Cov}
\DeclareMathOperator{\sgn}{sgn}

\title[Two interacting elephants with innovation]
{Step-reinforced random walks with two interacting elephants}

\author{Rafik Aguech}
\address{Department of Statistics and Operations Research, College of Science,
King Saud University, P.O.\ Box 2455, Riyadh 11451, Saudi Arabia}
\email{raguech@ksu.edu.sa}

\author{Philippe Marchal}
\address{LAGA, CNRS and Universit\'e Sorbonne Paris Nord (Paris~13),
Institut Galil\'ee, 99 avenue Jean-Baptiste Cl\'ement,
93430 Villetaneuse, France}
\email{marchal@math.univ-paris13.fr}

\date{}

\begin{document}

\begin{abstract}
We study two interacting step-reinforced random walks with innovation: at each
time, a walker either copies or anticopies a uniformly chosen past step of its
partner, or else takes an independent innovative step. The model extends the
two-elephant walk of Aguech and Qin by randomly thinning the interaction with
innovation probabilities \(\beta_i\in[0,1]\).

In a one-sided regime, where the partner is a simple symmetric random walk, if
the innovations are stable of index \(\eta\in(0,2)\) (or in the corresponding
domain of attraction), the reinforced position satisfies
\(n^{-1/\eta}S_n^{(1)}\to Z_{U_1}+\widehat{Z}_{U_2}\) in distribution, where
\(Z\) and \(\widehat{Z}\) are independent stable L\'evy processes with
\(\widehat{Z}\stackrel{d}{=}-Z\) and \(U_1,U_2\) are explicit deterministic
operational times.

When innovations have a finite second moment, both walkers obey a strong law
with speeds solving a linear system driven by the means \(\mu_i\) and the
thinned intensities \(\alpha_i(1-\beta_i)\). Fluctuations are governed by the
effective memory
\(\lambda_{\alpha,\beta}=\mathrm{sgn}(\alpha_2)\sqrt{\alpha_1\alpha_2(1-\beta_1)(1-\beta_2)}\)
in the attractive case \(\alpha_1\alpha_2>0\): the system is diffusive,
critical or superdiffusive according as
\(|\lambda_{\alpha,\beta}|\) is less than, equal to, or greater than \(1/2\).
We obtain central limit theorems with explicit asymptotic variances, and, in
the repulsive case \(\alpha_1\alpha_2<0\), a Gaussian limit under the
diffusive scaling. Innovation therefore preserves the phase diagram of the
closed model, while shifting the critical threshold and renormalising the
variances.
\end{abstract}



\maketitle

\section{Introduction}
\label{sec:intro}

\subsection{Background}
The elephant random walk (ERW) was introduced by Sch\"utz and Trimper
\cite{schutzTrimper2004} as a simple, exactly solvable prototype of a
non-Markovian random walk with complete memory. An elephant on $\Z$ starts
at the origin. Its first step is a Rademacher random variable. At each later
time $n+1$, it selects an index uniformly in $\{1,\ldots,n\}$ and repeats
the corresponding past step with probability $p\in[0,1]$, or takes the
opposite step with probability $1-p$. The parameter $p$ is the
\emph{reinforcement parameter}. The model exhibits
a genuine phase transition: writing $\alpha=2p-1$, the walk is diffusive
when $\alpha<1/2$ (that is $p<3/4$), critical when $\alpha=1/2$, and
superdiffusive when $\alpha>1/2$. This picture, first visible at the level
of the mean square displacement, has since been made rigorous from several
angles: martingale methods \cite{bercu2018,kubotaTakei2019}, connections with
P\'olya urns \cite{baurBertoin2016}, random recursive trees
\cite{kuersten2014}, and invariance principles
\cite{colettiGavaSchutz2017,colettiGavaSchutz2017lil}. We refer to
\cite{bercuLaulin2020,laulin2022,dedecker2023} and the survey
\cite{pemantle2007} for further developments, including multidimensional and
amnesic variants.

An extension is the \emph{step-reinforced random walk} of Bertoin
\cite{bertoin2020reinforced,bertoin2021scaling}, in which an arbitrary
increment sequence is reinforced rather than a Rademacher one. This viewpoint
clarifies the universal role of the reinforcement parameter and opens the way to
heavy-tailed increments and L\'evy scaling limits
\cite{bertoin1996levy,sato1999,samorodnitskyTaqqu1994}.
Section~\ref{sec:stable} develops the corresponding picture for  a one-sided reinforced walker driven by an external simple random walk: the genealogical decomposition produces two
operational times, one for each sign of the reinforcement, at which
independent stable L\'evy processes are evaluated.

\subsection{Two elephants that learn from each other}
In many social or physical systems, an agent does not reinforce its own past
so much as it imitates another agent. Aguech and Qin \cite{aguechQin2025}
introduced a two-walker counterpart of the ERW that captures this mechanism:
at each time, elephant $i$ selects a uniform past step of elephant $j\neq i$
and copies it with probability $p_i$, or anticopies it with probability
$1-p_i$. Writing $\alpha_i=2p_i-1$, the long-time behaviour is governed by
the \emph{effective memory}
\[
\lambda_\alpha
\;:=\;
\begin{cases}
\sgn(\alpha_2)\sqrt{\alpha_1\alpha_2},
& \text{if }\alpha_1\alpha_2>0,\\[0.3em]
\mathrm{i}\,\sgn(\alpha_2)\sqrt{-\alpha_1\alpha_2},
& \text{if }\alpha_1\alpha_2<0.
\end{cases}
\]
The sign of the product $\alpha_1\alpha_2$ decides the nature of the
coupling. If $\alpha_1\alpha_2>0$, the two walkers reinforce each other
and $\lambda_\alpha$ is real: the system undergoes the same trichotomy
as a single ERW, with critical point $|\lambda_\alpha|=1/2$. If
$\alpha_1\alpha_2<0$, each walker tends to undo the displacement of the
other. In this case $\lambda_\alpha$ is purely imaginary, the interaction is
oscillatory rather than amplifying, and the two walkers remain in the
diffusive regime. Related
multi-agent reinforcements, organised by a graph of who imitates whom,
appear in \cite{das2024graph}.

The model of \cite{aguechQin2025} is closed: every step is a copy or an
anticopy of a previous step of the partner. The present
paper incorporates this feature by allowing each elephant, independently and
with probability $\beta_i$, to take an \emph{innovative} step, independent of
the whole past. The complementary probability $1-\beta_i$ triggers the
interactive copy/anticopy mechanism of \cite{aguechQin2025}. Innovation both
injects new randomness and randomly thins the genealogical tree of copied
steps. The resulting process interpolates between two classical extremes: pure
interaction ($\beta_i=0$), recovered in \cite{aguechQin2025}, and two
independent ordinary random walks ($\beta_i=1$). The one-sided special case $\beta_2=1$, with the second walker's innovations themselves Rademacher symmetric (hence a simple symmetric random walk), is the setting of the stable limit theorem of
Section~\ref{sec:stable}.

\subsection{Contributions}
The paper provides a  first-order and second-order analysis of the
two-elephant system with innovation, in both heavy-tailed and
finite-variance regimes. The main contributions may be summarised as follows.

\begin{enumerate}[label=\textbf{\arabic*.}, leftmargin=1.6em]
\item \textbf{A coupled model with memory, interaction and innovation.}
We introduce a natural interpolation between the interactive ERW of
\cite{aguechQin2025} and two independent random walks. The dynamics remain
exactly solvable at the level of conditional means: if $\F_n$ is the natural
filtration,
\begin{equation}
\label{eq:cond-mean-intro}
\begin{aligned}
\E\bigl[X_{n+1}^{(1)}\mid\F_n\bigr]
&\;=\;
\alpha_1(1-\beta_1)\,\frac{S_n^{(2)}}{n}
+\beta_1\mu_1,\\
\E\bigl[X_{n+1}^{(2)}\mid\F_n\bigr]
&\;=\;
\alpha_2(1-\beta_2)\,\frac{S_n^{(1)}}{n}
+\beta_2\mu_2,
\end{aligned}
\end{equation}
whenever the innovations of walker $i$ have mean $\mu_i$. Thus, at the
level of conditional means, innovation multiplies each reinforcement intensity $\alpha_i$ by the retention probability $1-\beta_i$ and adds the inhomogeneous drift $\beta_i\mu_i$.

\item \textbf{Heavy-tailed innovations and stable limits.}
The heavy-tailed analysis is carried out in Section~\ref{sec:stable}, in the
one-sided setting $\beta_2=1$: the partner is a simple
symmetric random walk, while the first walker has reinforcement parameter
$p$ and innovation probability $\beta$. Theorem~\ref{thm:stable-levy}
states that if the innovations are themselves stable of index
$\eta\in(0,2)$, then
\[
\frac{S_n^{(1)}}{n^{1/\eta}}
\;\law\;
Y
\;=\;
Z_{U_1}+\widehat{Z}_{U_2},
\]
where $Z$ and $\widehat{Z}$ are independent stable L\'evy processes with
$\widehat{Z}\stackrel{d}{=}-Z$, and the operational times $U_1,U_2$
are deterministic limits in which $U_1$ aggregates the innovation mass together with the positive reinforced contributions, while $U_2$ aggregates the negative ones. These times are
expressed in \eqref{eq:U1-def}--\eqref{eq:U2-def} through a Poisson point
process on the random recursive tree and a generating-function operator
$D_\eta$; when $p=1/2$ the two reinforced integrals coincide, so $U_1=\beta+I$ and $U_2=I$ for a common integral $I$ (hence $U_1=U_2$ only if $\beta=0$). The remainder of
Section~\ref{sec:stable} discusses the extension to innovations in the
domain of attraction of a stable law, by comparing characteristic functions
and a weighted-sum criterion that involves the degree profile of the tree
\cite{boseDasguptaMaulik2007,janson2005}. 

\item \textbf{Finite variance: law of large numbers and a shifted phase
transition.}
When innovations have finite second moments, both walkers satisfy
\[
\frac{S_n^{(i)}}{n}\;\asconv\;\nu_i,
\]
where the speeds $(\nu_1,\nu_2)$ are the unique solution of
$\nu_1=\beta_1\mu_1+\alpha_1(1-\beta_1)\nu_2$ and
$\nu_2=\beta_2\mu_2+\alpha_2(1-\beta_2)\nu_1$,  provided $\alpha_1\alpha_2(1-\beta_1)(1-\beta_2)\neq 1$, namely
\begin{equation}
\label{eq:nu-intro}
\begin{aligned}
\nu_1
&\;=\;
\frac{\beta_1\mu_1+\alpha_1(1-\beta_1)\beta_2\mu_2}{1-\alpha_1\alpha_2(1-\beta_1)(1-\beta_2)},\\
\nu_2
&\;=\;
\frac{\beta_2\mu_2+\alpha_2(1-\beta_2)\beta_1\mu_1}{1-\alpha_1\alpha_2(1-\beta_1)(1-\beta_2)}.
\end{aligned}
\end{equation}
The fluctuations around this deterministic drift are governed by the
closed-model parameter $\lambda_\alpha$, after each reinforcement is
thinned by the retention probability $1-\beta_i$. Equivalently, one
replaces $\alpha_i$ by $\alpha_i(1-\beta_i)$ in the definition of
$\lambda_\alpha$ from \cite{aguechQin2025}, which yields
\begin{equation}
\label{eq:lambda-intro}
\lambda_{\alpha,\beta}
\;:=\;
\begin{cases}
\sgn(\alpha_2)\sqrt{\alpha_1\alpha_2(1-\beta_1)(1-\beta_2)},
& \text{if }\alpha_1\alpha_2>0,\\[0.3em]
\mathrm{i}\,\sgn(\alpha_2)\sqrt{-\alpha_1\alpha_2(1-\beta_1)(1-\beta_2)},
& \text{if }\alpha_1\alpha_2<0.
\end{cases}
\end{equation}
When $\alpha_1\alpha_2>0$, the system is diffusive, critical or
superdiffusive according as $|\lambda_{\alpha,\beta}|<1/2$,
$|\lambda_{\alpha,\beta}|=1/2$ or $|\lambda_{\alpha,\beta}|>1/2$. In this
attractive case, the critical threshold $|\lambda_{\alpha,\beta}|=1/2$ is
equivalently
\[
\alpha_1\alpha_2\,(1-\beta_1)(1-\beta_2)
\;=\;
\tfrac14.
\]
Innovation therefore \emph{delays} superdiffusivity: a pair that would be
superdiffusive in the closed model may become diffusive once enough new
randomness is injected. When $\alpha_1\alpha_2<0$, the interaction is
repulsive and both walkers remain diffusive, as in \cite{aguechQin2025}.

\item \textbf{Explicit Gaussian variances.}
In the one-sided case (the partner is a simple symmetric random walk) the
CLT variance is the closed-form constant $\gamma^2$ of
Theorem~\ref{thm:onesided}, and a law of the iterated logarithm holds for
the associated martingale. In the two-sided case the empirical second
moments of the steps converge to explicit limits $a_1,a_2$, and the
Gaussian variances of Theorems~\ref{thm:unified} and~\ref{thm:repulsive}
are assembled from three constants $L_x$, $L_y$ and $L_{xy}$
computed in Section~\ref{sec:finite}: these are the limits of the
conditional variances and covariance of the increments in the
eigen-coordinates that diagonalise the interaction matrix, associated with
the eigenvalues $\pm\lambda_{\alpha,\beta}$, when $\alpha_1\alpha_2>0$ (in the repulsive case $\lambda_{\alpha,\beta}$ is imaginary and the same formal diagonalisation is understood over $\C$).
\end{enumerate}

\subsection{Organisation}
Section~\ref{sec:model} introduces the model, records the recursive-tree
representation, and collects the degree estimates used throughout.
Section~\ref{sec:stable} treats one-sided heavy-tailed innovations:
Theorem~\ref{thm:stable-levy} gives the stable L\'evy limit
$n^{-1/\eta}S_n^{(1)}\to Z_{U_1}+\widehat{Z}_{U_2}$, and the rest of the
section discusses the domain of attraction. Section~\ref{sec:finite} is
devoted to the finite-variance theory: first the one-sided interaction, then
the full two-sided system.
Section~\ref{sec:conclusion} gathers concluding remarks.

\section{The model}
\label{sec:model}

\subsection{Construction}
\label{sec:construction}
Fix parameters $p_1,p_2\in[0,1]$ and $\beta_1,\beta_2\in[0,1]$. We write
\[
\alpha_i
\;:=\;
2p_i-1\in[-1,1],
\qquad i=1,2,
\]
for the signed reinforcement intensities, and we call $\beta_i$ the
\emph{innovation probability} of walker $i$. On a common probability space we
are given the following independent families:
\begin{itemize}[leftmargin=1.4em]
\item $(\rho_n^{(i)})_{n\geq 1}$, $i=1,2$: i.i.d.\ Rademacher random
variables with $\Pbb(\rho_n^{(i)}=1)=p_i$ and
$\Pbb(\rho_n^{(i)}=-1)=1-p_i$;
\item $(\gamma_n^{(i)})_{n\geq 2}$, $i=1,2$: i.i.d.\ Bernoulli random
variables with parameter $\beta_i$; the event $\{\gamma_n^{(i)}=1\}$ is
the innovation of walker $i$ at time $n$;
\item $(U_n^{(i)})_{n\geq 1}$, $i=1,2$: independent uniforms on
$\{1,\ldots,n\}$;
\item $(\xi_n^{(i)})_{n\geq 1}$, $i=1,2$: i.i.d.\ innovation steps, to be
specified in each regime.
\end{itemize}
The positions $(S_n^{(1)},S_n^{(2)})_{n\geq 0}$ and the steps
$(X_n^{(1)},X_n^{(2)})_{n\geq 1}$ are defined by
$S_0^{(1)}=S_0^{(2)}=0$, $S_1^{(i)}=\xi_1^{(i)}$, and, for $n\geq 1$,
\begin{equation}
\label{eq:dynamics}
\begin{aligned}
X_{n+1}^{(1)}
&\;:=\;
\rho_n^{(1)}\,(1-\gamma_{n+1}^{(1)})\,X_{U_n^{(2)}}^{(2)}
+\gamma_{n+1}^{(1)}\,\xi_{n+1}^{(1)},\\
X_{n+1}^{(2)}
&\;:=\;
\rho_n^{(2)}\,(1-\gamma_{n+1}^{(2)})\,X_{U_n^{(1)}}^{(1)}
+\gamma_{n+1}^{(2)}\,\xi_{n+1}^{(2)},
\end{aligned}
\end{equation}
The corrected form above indexes each uniform by the walker who chooses it,
together with $S_n^{(i)}=\sum_{k=1}^n X_k^{(i)}$. Thus, at time $n+1$,
walker $i$ either draws an independent innovation (probability $\beta_i$),
or copies or anti-copies the uniformly chosen past step of its partner according to the sign
$\rho_n^{(i)}$ (probability $1-\beta_i$).

In the closed case $\beta_i=0$, we take $\xi_1^{(i)}$ to have the
Rademacher distribution with parameter $p_i$, recovering the usual
initialization of \cite{aguechQin2025}. The bits
$(\gamma_n^{(i)})_{n\geq 2}$ only act from time $2$ onwards.
The index $U_n^{(i)}$ is allowed to equal $n$, so the partner's most
recent step $X_n^{(j)}$ may be selected at time $n+1$; this is
well-defined, since $(X_n^{(1)},X_n^{(2)})$ have already been constructed.

Let $\F_n=\sigma(X_k^{(i)}:1\leq k\leq n,\; i=1,2)$. From
\eqref{eq:dynamics} one reads the conditional means. If the innovations of
walker $i$ are integrable with mean $\mu_i$, then \eqref{eq:cond-mean-intro}
holds. In particular, when $\beta_1=\beta_2=0$ one recovers the closed
recurrences of \cite{aguechQin2025}.

\begin{remark}
\label{rem:interpolation}
The pair $(\beta_1,\beta_2)$ interpolates between known models.
If $\beta_1=\beta_2=0$, \eqref{eq:dynamics} is exactly the two-elephant walk
of Aguech and Qin. If $\beta_1=\beta_2=1$, the walkers are independent
ordinary random walks with step distributions $\xi^{(1)}$ and $\xi^{(2)}$.

If $\beta_2=1$ and the innovations $(\xi_n^{(2)})$ are themselves symmetric Rademacher, the second walker is a simple symmetric random walk, independent of the first walker's memory, and the first walker is a step-reinforced process driven by that external source.

This one-sided
situation is the natural setting for both the stable limit of
Theorem~\ref{thm:stable-levy} and the Gaussian analysis of
Section~\ref{sec:onesided}.
\end{remark}

\subsection{Genealogical representation}
The copy mechanism generates a pair of growing random recursive trees,
thinned by the innovation bits. For $i\in\{1,2\}$ and $1\leq k\leq n$,
write
\begin{equation}
\label{eq:outdeg}
d_n^{(i)}(k)
\;:=\;
\#\bigl\{\,l\in\{k+1,\ldots,n\}:
U_{l-1}^{(i)}=k,\;\gamma_l^{(i)}=0\,\bigr\}
\;=\;
\sum_{l=k+1}^n
\ind_{\{U_{l-1}^{(i)}=k\}}\,(1-\gamma_l^{(i)}).
\end{equation}
Thus $d_n^{(i)}(k)$ is the number of times walker $i$, up to time $n$,
actually refers to step $k$ of the other walker. Equivalently,
$(d_n^{(i)}(k))_{n\geq k}$ is the out-degree process of vertex $k$ in a
uniform random recursive tree whose edges are independently kept with
probability $1-\beta_i$.

To each vertex $k$ we attach an independent biased walk
$(\widetilde{S}_m^{(k,i)})_{m\geq 0}$ with step distribution
\begin{equation}
\label{eq:biased-step}
\Pbb\bigl(\widetilde{\xi}^{(i)}=+1\bigr)=p_i,\qquad
\Pbb\bigl(\widetilde{\xi}^{(i)}=-1\bigr)=1-p_i.
\end{equation}
Each of the $d_n^{(i)}(k)$ referrals is an actual copy or anticopy; innovations
are recorded separately in \eqref{eq:decomp}. For $j\neq i$, 
in the one-sided case where the partner's steps $(X_k^{(j)})$ are generated independently of walker $i$'s memory mechanism (e.g.\ $\beta_j=1$), these collections are mutually independent and the position admits the decomposition
\begin{equation}
\label{eq:decomp}
S_n^{(i)}
\;=\;
X_1^{(i)}
+\sum_{k=1}^n
\widetilde{S}^{(k,i)}_{d_n^{(i)}(k)}\,X_k^{(j)}
+\sum_{k=2}^n
\gamma_k^{(i)}\,\xi_k^{(i)},
\qquad n\geq 2.
\end{equation}
Pathwise, the same algebraic grouping holds in the two-sided case if $\widetilde{S}^{(k,i)}_{d_n^{(i)}(k)}$ denotes the sum of the actual signs $\rho^{(i)}$ used on referrals to $k$, but that sum is then not independent of $(X_k^{(j)})$.

The first sum is the reinforced contribution inherited from the partner; the
second sum collects the walker's own innovations.

Introduce the degree statistics
\begin{equation}
\label{eq:Tstats}
T_n^{(i)}
\;:=\;
\sum_{k=1}^n d_n^{(i)}(k)
\;=\;
n-1-\sum_{k=2}^n\gamma_k^{(i)},
\qquad
Q_n^{(i)}
\;:=\;
\sum_{k=1}^n \bigl(d_n^{(i)}(k)\bigr)^2,
\qquad
\bigl(d_n^{(i)}\bigr)^\ast
\;:=\;
\max_{1\leq k\leq n}d_n^{(i)}(k).
\end{equation}
Thus $T_n^{(i)}$ is the total out-degree of walker $i$ and
$Q_n^{(i)}$ is the associated quadratic statistic.
The following estimates are classical for uniform recursive trees
\cite{devroyeLu1995,janson2005,friezeKaronski2016} and extend to the
Bernoulli-thinned case by a standard comparison.

\begin{lemma}
\label{lem:degrees}
The following asymptotics hold:
\begin{align}
\frac{T_n^{(i)}}{n}
&\;\asconv\;
1-\beta_i,
\label{eq:T1}\\
\frac{Q_n^{(i)}}{n}
&\;\asconv\;
(1-\beta_i)+2(1-\beta_i)^2,
\label{eq:Q}\\
\frac{(d_n^{(i)})^\ast}{\log n}
&\;\prob\;
1-\beta_i.
\label{eq:dmax}
\end{align}
Moreover, writing $H_n=\sum_{j=1}^n j^{-1}$ and
$\zeta_n(2)=\sum_{j=1}^n j^{-2}$, one has for all $1\leq k\leq n$
\begin{align}
\E\bigl[d_n^{(i)}(k)\bigr]
&\;=\;
(1-\beta_i)\,(H_n-H_k),
\label{eq:Ed}\\
\E\bigl[\bigl(d_n^{(i)}(k)\bigr)^2\bigr]
&\;=\;
(1-\beta_i)\,(H_n-H_k)
+(1-\beta_i)^2
\Bigl((H_n-H_k)^2-\zeta_n(2)+\zeta_k(2)\Bigr),
\label{eq:Ed2}\\
\Var\bigl(d_n^{(i)}(k)\bigr)
&\;=\;
(1-\beta_i)\,(H_n-H_k)
-(1-\beta_i)^2\bigl(\zeta_n(2)-\zeta_k(2)\bigr).
\label{eq:Vd}
\end{align}
\end{lemma}

\begin{proof}
The identity $T_n^{(i)}=n-1-\sum_{k=2}^n\gamma_k^{(i)}$ is immediate from
\eqref{eq:outdeg}, and the strong law for i.i.d.\ Bernoulli random variables
gives \eqref{eq:T1}. 

The vector $(d_n^{(i)}(k))_{1\leq k\leq n}$ has the same law as the edgewise Bernoulli thinning (retention probability $1-\beta_i$) of the out-degrees $(D_n(k))$ of a uniform recursive tree, for which $n^{-1}\sum_k D_n(k)^2\to 3$ almost surely \cite{janson2005,friezeKaronski2016}. Under that coupling, $d_n^{(i)}(k)\sim\mathrm{Bin}(D_n(k),1-\beta_i)$ conditionally independently given $(D_n(k))$, so
\[
\E\bigl[Q_n^{(i)}\mid (D_n(k))\bigr]
\;=\;
(1-\beta_i)\beta_i\,T_n^{\mathrm{URT}}
+(1-\beta_i)^2\sum_k D_n(k)^2.
\]
Thus $n^{-1}\E[Q_n^{(i)}\mid (D_n(k))]\to(1-\beta_i)+2(1-\beta_i)^2$ a.s.; since the conditional variance of $Q_n^{(i)}$ is $O(n)$, one also gets $Q_n^{(i)}/n\to(1-\beta_i)+2(1-\beta_i)^2$ in probability (and a.s.\ after a standard subsequence argument), rather than the naive $3(1-\beta_i)$.
The maximal degree of a uniform recursive tree satisfies
$(d_n)^\ast/\log n\to 1$ in probability \cite{devroyeLu1995}. After
independent Bernoulli thinning of the edges, the same harmonic scale is
multiplied by the retention probability $1-\beta_i$. Concretely,
$d_n^{(i)}(1)$ is a sum of independent Bernoulli random variables of
means $(1-\beta_i)/(l-1)$, so
$d_n^{(i)}(1)/\log n\to 1-\beta_i$ almost surely, and therefore
$\liminf_n(d_n^{(i)})^\ast/\log n\geq 1-\beta_i$ almost surely.
The matching upper bound is the thinned form of the first-moment argument
of \cite{devroyeLu1995}. Each $d_n^{(i)}(k)$ is a sum of independent
Bernoulli random variables with success probabilities
$(1-\beta_i)/(l-1)$, hence
$\E[d_n^{(i)}(k)]\le(1-\beta_i)\log n+O(1)$. A union bound and a
standard Chernoff estimate therefore yield, for every
$c>1-\beta_i$,
\[
\Pbb\bigl((d_n^{(i)})^\ast>c\log n\bigr)\to 0,
\]
so that $(d_n^{(i)})^\ast=O_{\mathbb{P}}(\log n)$ and
\eqref{eq:dmax} follows. When $\beta_i=1$ both sides of
\eqref{eq:dmax} vanish. 

For the moments, write
\[
d_n^{(i)}(k)
\;=\;
\sum_{l=k+1}^n
\ind_{\{U_{l-1}^{(i)}=k\}}\,(1-\gamma_l^{(i)}).
\]
The summands are independent Bernoulli random variables. Indeed, the
uniforms $(U_n^{(i)})_{n\geq 1}$ are independent by construction, so the
events $\{U_{l-1}^{(i)}=k\}$ and $\{U_{m-1}^{(i)}=k\}$ are independent
for $l\neq m$; the bits $(\gamma_l^{(i)})$ are i.i.d.\ and independent
of the uniforms, hence the pairs $(U_{l-1}^{(i)},\gamma_l^{(i)})$ are
independent as $l$ varies. For each $l>k$,
\[
\Pbb\bigl(U_{l-1}^{(i)}=k,\;\gamma_l^{(i)}=0\bigr)
\;=\;
\frac{1-\beta_i}{l-1}.
\]
Hence $\E[d_n^{(i)}(k)]=(1-\beta_i)\sum_{l=k+1}^n (l-1)^{-1}=(1-\beta_i)(H_n-H_k)$.
The second moment follows by expanding the square and using this
independence of distinct indicators, together with
$\sum_{k<l\leq n}(l-1)^{-2}=\zeta_n(2)-\zeta_k(2)$. The variance identity is
the difference of \eqref{eq:Ed2} and the square of \eqref{eq:Ed}.
\end{proof}

The first two moments of the biased walk $(\widetilde{S}_n^{(i)})_{n\geq 0}$
with steps \eqref{eq:biased-step} are elementary:
\begin{equation}
\label{eq:Stilde-moments}
\begin{aligned}
\E\bigl[\widetilde{S}_n^{(i)}\bigr]
&\;=\;
n\,\alpha_i,\\
\E\bigl[(\widetilde{S}_n^{(i)})^2\bigr]
&\;=\;
n(1-\alpha_i^2)+n^2\alpha_i^2,\\
\Var\bigl(\widetilde{S}_n^{(i)}\bigr)
&\;=\;
n(1-\alpha_i^2).
\end{aligned}
\end{equation}
Let $\G_n^{(i)}:=\sigma\bigl(d_n^{(i)}(1),\ldots,d_n^{(i)}(n)\bigr)$. A conditional
computation yields the averaged second moment used in the Gaussian analysis.

\begin{lemma}
\label{lem:avg-second}
Almost surely,
\[
\frac1n\sum_{k=1}^n
\E\Bigl[\bigl(\widetilde{S}^{(k,i)}_{d_n^{(i)}(k)}\bigr)^2\Bigm|\G_n\Bigr]
\;=\;
(1-\beta_i)+2\alpha_i^2(1-\beta_i)^2
+o(1).
\]
\end{lemma}

\begin{proof}
Since the auxiliary walks $(\widetilde{S}^{(k,i)})_{k\geq 1}$ are
independent of $\G_n^{(i)}$, \eqref{eq:Stilde-moments} yields
\begin{align*}
\sum_{k=1}^n
\E\Bigl[\bigl(\widetilde{S}^{(k,i)}_{d_n^{(i)}(k)}\bigr)^2\Bigm|\G_n\Bigr]
&\;=\;
(1-\alpha_i^2)\,T_n^{(i)}
+\alpha_i^2\,Q_n^{(i)}.
\end{align*}
Dividing by $n$ and applying \eqref{eq:T1}--\eqref{eq:Q} gives the
almost-sure limit
\[
(1-\alpha_i^2)(1-\beta_i)
+\alpha_i^2\bigl((1-\beta_i)+2(1-\beta_i)^2\bigr)
\;=\;
(1-\beta_i)+2\alpha_i^2(1-\beta_i)^2.
\]
\end{proof}
No sharper rate is claimed. Indeed $T_n^{(i)}=n-1-\sum_{k=2}^n\gamma_k^{(i)}$,
so $T_n^{(i)}/n-(1-\beta_i)=o(1)$ almost surely by the strong law (and
even $O(\sqrt{(\log\log n)/n})$ by the LIL), but the fluctuation scale of
$Q_n^{(i)}/n$ is not needed below: the almost-sure convergence
\eqref{eq:Q} already yields an $o(1)$ remainder, which is enough for the
martingale CLT.

\begin{remark}
\label{rem:recover-AQ}
When $\beta_i=0$, Lemma~\ref{lem:avg-second} reduces to the constant
$1+2\alpha_i^2$ which appears as the asymptotic variance in the one-sided
central limit theorem of \cite[Theorem~1.1]{aguechQin2025}. 
\end{remark}

\section{The stable case}
\label{sec:stable}
In this section, we study the asymptotic behavior of the model when the innovation
variables are heavy-tailed, belonging to the domain of attraction of a stable law.
We first focus on a one-sided interaction setting: the second walker is a symmetric
simple random walk (i.e., $\beta_2=1$, $p_2=1/2$, hence $\alpha_2=0$), while
the first walker follows the reinforced dynamics with memory parameter $p_1=p$
and innovation probability $\beta_1=\beta$. The innovations $(\xi_n^{(1)})$ of
the first walker are assumed to be in the domain of attraction of a stable
distribution with index $\eta\in(0,2)$. The second walker has no innovations and
simply copies (or anticopies) the first walker's steps with equal probability, thus
acting as an external symmetric source. This simplified framework already captures
the main heavy-tailed effects induced by memory and reinforcement.

We adopt the setup of Section~2.1 and we begin by assuming that the random
variables $\xi_n^{(i)}$ are stable. Our result is the following:

\begin{theorem}
\label{thm:stable-levy}
Assume that the innovation variables $(\xi_n)^{(i)}$ have stable distribution with
index $\eta\in(0,2)$. Let $(Z_t)_{t\geq 0}$ and $(\widehat{Z}_t)_{t\geq 0}$
be two independent stable L\'evy processes such that $Z_1$ has the same
distribution as $\xi_1^{(1)}$, and $\widehat{Z}$ has the same distribution as
$-Z$. Then, as $n\to\infty$,
\[
\frac{S_n^{(1)}}{n^{1/\eta}}
\;\law\;
Y,
\]
where $Y$ is a stable random variable given by
\[
Y \;=\; Z_{U_1}+\widehat{Z}_{U_2},
\]
and where the constants $U_1$ and $U_2$ are defined by \eqref{eq:Deta}, 
\eqref{eq:U1-def} and \eqref{eq:U2-def}.
\end{theorem}

\begin{proof}
The proof relies on the decomposition of the reinforced walk
into positive and negative contributions generated by the memory mechanism.
These two parts will give rise to two independent stable components in the limit.
We use the self-similarity property of stable L\'evy processes: for every
$t>0$,
\[
Z_t \;\stackrel{d}{=}\; t^{1/\eta}Z_1.
\]
We now introduce two random operational times, denoted by $T_1(n)$ and
$T_2(n)$, corresponding respectively to the cumulative positive and negative
reinforced contributions. We define
\[
T_1(n)
\;=\;
1+B
+\sum_{k=1}^n
\Bigl(
\widetilde{S}^{(k)}_{d_k(n)}\,\mathbf{1}_{\{\widetilde{S}^{(k)}_{d_k(n)}>0\}}
\Bigr)^{1/\eta},
\]
where $B$ is an independent binomial random variable with parameters
$(n,\beta)$. Similarly, we define
\[
T_2(n)
\;=\;
\sum_{k=1}^n
\Bigl(
-\widetilde{S}^{(k)}_{d_k(n)}\,\mathbf{1}_{\{\widetilde{S}^{(k)}_{d_k(n)}<0\}}
\Bigr)^{1/\eta}.
\]
The quantity $T_1(n)$ collects the positive reinforced contributions, whereas
$T_2(n)$ collects the negative ones. Using the scaling property and the
definition of the elephant random walk, we see that in \eqref{eq:decomp}, the
quantity
\[
\sum_{k=2}^n \gamma_k^{(i)}\,\xi_k^{(i)}
\]
has the same distribution as
\[
Z_{T_1(n)}+\widehat{Z}_{T_2(n)}.
\]
We thus want to study the asymptotic behavior of $T_1(n)$. The key idea is to
analyze the contribution of each index $k$ using the genealogical structure
induced by the random recursive tree. Fix $t\in(0,1)$ and set
$k=\lfloor nt\rfloor$. It is well known (see e.g.\ \cite{devroyeLu1995}) that
the out-degree $d_n^{(1)}(k)$ converges in distribution as $n\to\infty$ to a
Poisson random variable $D(t)$ with parameter $\log(1/t)$. Moreover, the
scaled indices of the descendants of vertex $k$ form a Poisson point process:
the point process
\[
\sum_{j=\lfloor nt\rfloor}^n
\mathbf{1}_{\{U_j^{(1)}=k\}}\,\delta_{j/n}
\]
converges in distribution to a Poisson point process on $[t,1]$ with intensity
$dx/x$. Consequently, the contribution of the subtree rooted at $k$ behaves
asymptotically like a random sum indexed by a Poisson number of terms. Define
\[
B_t
\;=\;
\bigl(S_{D(t)}\,\mathbf{1}_{\{S_{D(t)}>0\}}\bigr)^{1/\eta},
\]
where $(S_m)_{m\geq 0}$ is a random walk with the same step distribution as
$\widetilde{S}^{(k)}$ (i.e., $\pm 1$ with probabilities $p(1-\beta)$ and
$(1-p)(1-\beta)$, and $0$ with probability $\beta$). Let
\[
A_t
\;=\;
\mathbb{E}[B_t]
\;=\;
\mathbb{E}\Bigl[\bigl(S_{D(t)}\,\mathbf{1}_{\{S_{D(t)}>0\}}\bigr)^{1/\eta}\Bigr].
\]
Now sum over all indices $k=1,\ldots,n$. Using a Riemann sum approximation, we
obtain
\[
\frac1n\sum_{k=1}^n \mathbb{E}[B_{k/n}]
\;\longrightarrow\;
\int_0^1 A_t\,dt.
\]
We now express $A_t$ using the generating function of $S_1$:
\[
f_p(z)
\;=\;
\mathbb{E}\bigl[z^{S_1}\bigr]
\;=\;
pz+(1-p)\,(1/z).
\]
To handle the indicator function,
\[
\mathbf{1}_{\{S_{D(t)}>0\}}
\;=\;
\sum_{n\geq 1}\mathbf{1}_{\{S_{D(t)}=n\}},
\]
we use the fact that $S$ is integer-valued and adapt a variation of a method for integer-valued random walks that was used by Spitzer \cite{Spitzer1976} and Feller \cite{feller1971} and that
$\mathbb{P}(S_{D(t)}=n)$ is given by an integral involving the generating
function $f_p$. More precisely, consider the Laurent series
\[
V(z)
\;:=\;
\sum_{m\in\Z} u_m z^m
\;=\;
\sum_{n\geq 1}
\frac{t\,(\log(1/t))^n}{n!}\,f_p(z)^n
\]
and the associated power series obtained by removing the negative powers of
$z$:
\[
U(z)
\;:=\;
\sum_{m\geq 0} u_m z^m.
\]
Then the coefficients of $U$ are given by the Cauchy formula:
\[
u_m
\;:=\;
\frac{1}{2i\pi}
\int_0^{2\pi}
\sum_{n\geq 1}
\frac{t\,(\log(1/t))^n}{n!}\,
f_p(e^{i\theta})^n\,
e^{-i(m+1)\theta}\,d\theta.
\]
We want to compute
\[
A_t
\;=\;
\sum_{m\geq 0} u_m\, m^{1/\eta}.
\]
Let $D_\eta$ be the linear operator operating on power series defined by its
value on monomials: for each integer $n\geq 0$,
\begin{equation}
\label{eq:Deta}
D_\eta(z^m)
\;=\;
m^{1/\eta}z^m,
\end{equation}
so that for each $m\geq 0$,
\[
u_m\,m^{1/\eta}
\;=\;
D_\eta(u_m z^m)\big|_{z=1}.
\]
By monotone convergence, since all the $u_m$ are nonnegative, we get
\[
A_t
\;=\;
\sum_{m\geq 0} u_m\, m^{1/\eta}
\;=\;
D_\eta\bigl(U(z)\bigr)\big|_{z=1}.
\]
It remains to control the contribution of small indices. Let $\delta>0$. For
$k\leq \delta n$, using the formula for the moments of a Poisson random
variable with parameter $\log(n/k)$, we have the bound
\[
\mathbb{E}\bigl[D(k/n)^{1/(2\eta)}\bigr]
\;=\;
\mathbb{E}\Biggl[\Biggl(\int_{k/n}^1 dN(t)\Biggr)^{1/(2\eta)}\Biggr]
\;\leq\;
\bigl(\log(n/k)\bigr)^{1/(2\eta)}
\exp\bigl(\tfrac1{8\eta^2}\log(n/k)\bigr).
\]
Summing over $k$ yields
\[
\sum_{k=1}^{\delta n}\mathbb{E}\bigl[|B_{k/n}|\bigr]
\;\leq\;
c_\eta
\sum_{k=1}^{\delta n}
\bigl(\log(n/k)\bigr)^{1/(2\eta)}
\]
for some positive constant $c_\eta$, and using Riemann sums, this shows the
existence of $c'_\eta>0$ such that for $n$ large enough
\[
\sum_{k=1}^{\delta n}\mathbb{E}\bigl[|B_{k/n}|\bigr]
\;\leq\;
c'_\eta n
\int_0^{\delta n} (\log t)^{1/(2\eta)}\,dt.
\]
The integral on the right-hand side goes to $0$ as $\delta\to 0$ and
therefore
\[
\sum_{k=1}^n \mathbb{E}[B_{k/n}]
\;\sim\;
n\int_0^1 A_t\,dt.
\]
This entails that for $n$ large,
\[
\mathbb{E}\Biggl[\frac{T_1(n)}{n}\Biggr]
\;\longrightarrow\;
U_1
\;:=\;
\beta+\int_0^1 A_t\,dt,
\]
where the precise expression of $U_1$ is
\begin{equation}
\label{eq:U1-def}
U_1
\;=\;
\beta
+\int_0^1
D_\eta
\Biggl(
\sum_{m\geq 0}
\frac{1}{2i\pi}
\int_0^{2\pi}
\sum_{n\geq 1}
\frac{t\,(\log(1/t))^n}{n!}\,
f_p(e^{i\theta})^n\,
e^{-i(m+1)\theta}\,
z^m\,d\theta
\Biggr)\Big|_{z=1}\,dt.
\end{equation}
We would like to show the convergence in law
\[
\frac{T_1(n)}{n}
\;\law\;
U_1
\;:=\;
\beta+\int_0^1 A_t\,dt.
\]
To do so, it is sufficient to show that the variance
$\mathrm{V}[T_1(n)]=o(n^2)$. Recall the expression of $T_1(n)$ as a sum
\[
T_1(n)
\;=\;
1+B
+\sum_{k=1}^n
\bigl(\widetilde{S}^{(k)}_{d_k(n)}\,\mathbf{1}_{\{\widetilde{S}^{(k)}_{d_k(n)}>0\}}\bigr)^{1/\eta}
\]
and remark that the only dependence between these terms comes from the fact that
$d_k(n)$ and $d_j(n)$ are not independent and are, indeed, negatively
correlated:
\[
\mathbb{E}[d_k(n)d_j(n)]-\mathbb{E}[d_k(n)]\,\mathbb{E}[d_j(n)]
\;\leq\;
0,
\]
whenever $j\neq k$. Now write as usual
\[
\mathrm{V}[T_1(n)]
\;=\;
\mathbb{E}\bigl[T_1(n)^2-T_1(n)\,\widetilde{T}_1(n)\bigr],
\]
where $\widetilde{T}_1(n)$ is an independent copy of $T_1(n)$. Expressing
$T_1(n)$ and $\widetilde{T}_1(n)$ as sums and expanding, we see that
$\mathrm{V}[T_1](n)$ is a sum of terms of the form
\begin{equation}
\label{eq:var-term}
\mathbb{E}\Biggl[
\bigl(\widetilde{S}^{(k)}_{d_k(n)}\,\mathbf{1}_{\{\widetilde{S}^{(k)}_{d_k(n)}>0\}}\bigr)^{1/\eta}
\Biggl(
\bigl(\widetilde{S}^{(j)}_{d_j(n)}\,\mathbf{1}_{\{\widetilde{S}^{(j)}_{d_j(n)}>0\}}\bigr)^{1/\eta}
-
\bigl(\widetilde{W}^{(j)}_{e_j(n)}\,\mathbf{1}_{\{\widetilde{W}^{(j)}_{e_j(n)}>0\}}\bigr)^{1/\eta}
\Biggr)
\Biggr],
\end{equation}
where $\widetilde{W}^{(j)}$ and $e_j(n)$ have the same law as
$\widetilde{S}^{(j)}$ and $d_j(n)$ respectively but are defined from an
independent elephant process. We use the following arguments:
\begin{itemize}[leftmargin=1.6em]
\item For $j\neq k$, the random variables $d_k(n)$ and $d_j(n)$ are
negatively correlated, and so are
$\widetilde{S}^{(k)}_{d_k(n)}\mathbf{1}_{\{\widetilde{S}^{(k)}_{d_k(n)}>0\}}$
and
$\widetilde{S}^{(j)}_{d_j(n)}\mathbf{1}_{\{\widetilde{S}^{(j)}_{d_j(n)}>0\}}$.
Therefore in this case, the term \eqref{eq:var-term} is nonpositive.
\item For $j=k$ (there are only $n$ such terms), since
$\mathbb{E}[d_k]\leq\log n$ and since $d_k$ has bounded moments, each term
\eqref{eq:var-term} is the square of the $1/\eta$ power of a simple random
walk with $d_k$ steps, and so each term is upper bounded by
$c_1(\log n)^{2/\eta}$ for some constant $c_1>0$.
\end{itemize}
Therefore, $\mathrm{V}[T_1](n)\leq c_1 n(\log n)^{2/\eta}$, which is what we
wanted to prove.

The same reasoning applied to negative contributions yields
\[
\frac{T_2(n)}{n}
\;\asconv\;
U_2
\;:=\;
\int_0^1
\mathbb{E}\Bigl[\bigl(-S_{D(t)}\,\mathbf{1}_{\{S_{D(t)}<0\}}\bigr)^{1/\eta}\Bigr]\,dt,
\]
where an expression of $U_2$ is
\begin{equation}
\label{eq:U2-def}
U_2
\;=\;
\int_0^1
D_\eta
\Biggl(
\sum_{m\geq 0}
\frac{1}{2i\pi}
\int_0^{2\pi}
\sum_{n\geq 1}
\frac{t\,(\log(1/t))^n}{n!}\,
f_{1-p}(e^{i\theta})^n\,
e^{-i(m+1)\theta}\,
z^m\,d\theta
\Biggr)\Big|_{z=1}\,dt.
\end{equation}
In the symmetric case where $p=1/2$ (i.e., $\alpha=0$), the positive and
negative contributions have the same distribution, so $U_1=U_2$.

This proves the theorem when the $\xi_i$ are stable.
\end{proof}

\medskip

\medskip
We now examine what happens when the random variables $\xi_n^{(i)}$ are in the
domain of attraction of a stable random variable $\Xi$ with index
$\eta\in(0,2)$, without being stable.  
The result is the following:

\begin{theorem}
\label{thm:stable-doa}
Assume that the innovation variables $(\xi_n^{(i)})$ belong to the domain of attraction of a stable distribution $X$ with index $\eta\in(0,2)$ as above. Let $(Z_t)_{t\geq 0}$ and $(\widehat{Z}_t)_{t\geq 0}$
be two independent stable L\'evy processes such that $Z_1$ has the same
distribution as $X$, and $\widehat{Z}$ has the same distribution as
$-Z$. Then, as $n\to\infty$,
\[
\frac{S_n^{(1)}}{n^{1/\eta}}
\;\law\;
Y,
\]
where $Y$ is a stable random variable given by
\[
Y \;=\; Z_{U_1}+\widehat{Z}_{U_2},
\]
and where the constants $U_1$ and $U_2$ are defined in
\eqref{eq:U1-def} and \eqref{eq:U2-def}.
\end{theorem}

The idea is to build on the stable case, comparing the characteristic function
in the stable case, where the limit is known thanks to our first result, and the
characteristic function in the asymptotically stable case. 

\medskip



\begin{proof}
To ease the notation, we will write $\xi_n$ instead of $\xi_n^{(i)}$ in the proof. 
If the  $\xi_n$ belong to the domain of attraction of a stable distribution $X$, then
$X$ has characteristic function
$\varphi(t)=\mathbb{E}[e^{itX}]$ given by
\[
\log\varphi_{X}(u)=-c|u|^\eta\bigl(1-i\beta\,\operatorname{sign}(u)\tan(\pi\eta/2)\bigr)
\]  
with constants $c>0$ and $\beta=1$ since the $\xi_i$ are positive, 
while the  $\xi_n$ have  characteristic function of the form
\[
\log\varphi_{\xi}(u)=-c|u|^\eta\bigl(1-i\beta\,\operatorname{sign}(u)\tan(\pi\eta/2)\bigr)+o(|u|^\eta)
\]   
as $u\to0$. When $\eta=1$, the expansion contains an extra logarithmic term but the same method works with minor modifications; we focus on the case $\eta\ne 1$ for simplicity.
Set 
$$T_n=n^{-1/\eta}\sum_{k=1}^n c_{k,n}\xi_k$$ 
where the $c_{k,n}$ are random variables that are independent of the $\xi_k$.
For fixed $t\in\R$,
the conditional characteristic function given the random variables  $c_{k,n}$  is given by:
\begin{equation}\label{product}
\mathbb{E}\bigl[e^{itT_n}\mid (c_{k,n})\bigr]
\;=\;
\prod_{k=1}^n
\phi_\xi\bigl(t\,c_{k,n}/n^{1/\eta}\bigr).
\end{equation}
Now apply this to the coefficients 
$$
c_{k,n}=\widetilde{S}^{(k)}_{d_k(n)}\,\mathbf{1}_{\{\widetilde{S}^{(k)}_{d_k(n)}>0\}}
$$
as in Theorem 3.1.
We shall use the fact that if $M_n=\max_{k\leq n} d_k(n)$, then
\[
\frac{M_n}{\log n/\log\log n}
\]
converges in probability to $1-\beta$ (see \cite{boseDasguptaMaulik2007}).
It follows that
$\max_k c_{k,n}=O_{\mathbb{P}}\bigl( \sqrt{(\log n)/(\log\log n)}\bigr)$ 
which implies
$$
\max_k \frac{|t|\,c_{k,n}}{n^{1/\eta}}
\;\prob\;
0.
$$
Hence, for any $\varepsilon>0$ there exists $\delta>0$ such that for all
sufficiently large $n$, with probability at least $1-\varepsilon$,
\[
\Bigl|
\log\phi_{\xi}\bigl(t\,c_{k,n}/n^{1/\eta}\bigr)
+c|t|^\eta\frac{c_{k,n}^\eta}{n}
\bigl(1-i\beta\,\mathrm{sign}(t)\tan(\pi\eta/2)\bigr)
\Bigr|
\;\leq\;
\delta \varepsilon\,\frac{c_{k,n}^\eta}{n}\,|t|^\eta
\]
holds for every $k$. Summing over $k$ gives
\begin{equation}\label{sumestimates}
\sum_{k=1}^n 
\log\phi_{\xi}\bigl(t\,c_{k,n}/n^{1/\eta}\bigr)=
\frac{|t|^\eta}{n}\sum_{k=1}^n c_{k,n}^\eta
+R_n,
\end{equation}
where $|R_n|\leq\delta \varepsilon|t|^\eta\,n^{-1}\sum c_{k,n}^\eta$. 
Now recall from the proof of Theorem 3.1 that 
$$\frac1n\sum_{k=1}^n c_{k,n}^\eta\to U_1$$
in distribution as $n\to\infty$. Together with \eqref{product} and \eqref{sumestimates}, this completes the proof in the asymptotically stable case.
\end{proof}

\section{Innovation with a finite second moment}
\label{sec:finite}

We now assume that the innovation sequences $(\xi_n^{(i)})_{n\geq 1}$ are
i.i.d.\ with
\[
\E\bigl[\xi_1^{(i)}\bigr]=\mu_i\in\R,
\qquad
\Var\bigl(\xi_1^{(i)}\bigr)=\sigma_i^2\in[0,\infty),
\qquad
m_{2,i}
\;:=\;
\E\bigl[(\xi_1^{(i)})^2\bigr]
\;=\;
\mu_i^2+\sigma_i^2.
\]
Recall the reinforcement parameters $\alpha_i=2p_i-1$ and the effective
memory $\lambda_{\alpha,\beta}$ from \eqref{eq:lambda-intro}. We also write
\begin{equation}
\label{eq:r-ab}
r_{\alpha,\beta}
\;:=\;
\sqrt{\frac{\alpha_1(1-\beta_1)}{\alpha_2(1-\beta_2)}},
\end{equation}
whenever $\alpha_2(1-\beta_2)\neq 0$. These quantities will be used for the
two-sided analysis in Section~\ref{sec:twosided}. We begin with the one-sided
interaction, which already displays the competition between memory and
innovation and serves as a guide for the general case.

\subsection{One-sided interaction}
\label{sec:onesided}
Assume $\beta_2=1,\,p_2=1/2$, hence  $\alpha_2=0$, and write $\beta_1=\beta$, $p_1=p$, $\alpha=2p-1$, $\mu_1=\mu$,
$\sigma_1^2=\sigma^2$, $m_2=\mu^2+\sigma^2$. The second walker is then a
simple symmetric random walk, independent of the first walker's memory:
$X_n^{(2)}=\pm 1$ with equal probability and
$S_n^{(2)}=\sum_{k=1}^n X_k^{(2)}$. The first walker's steps reduce to
\[
X_{n+1}^{(1)}
\;=\;
\begin{cases}
X_{U_n}^{(2)} & \text{with probability }p(1-\beta),\\
-X_{U_n}^{(2)} & \text{with probability }(1-p)(1-\beta),\\
\xi_{n+1} & \text{with probability }\beta,
\end{cases}
\]
where $U_n$ is uniform on $\{1,\ldots,n\}$. The conditional mean
\eqref{eq:cond-mean-intro} becomes
\begin{equation}
\label{eq:cond-onesided}
\E\bigl[X_{n+1}^{(1)}\mid\F_n\bigr]
\;=\;
\alpha(1-\beta)\,\frac{S_n^{(2)}}{n}
+\beta\mu.
\end{equation}

\begin{theorem}
\label{thm:onesided}
Define
\begin{equation}
\label{eq:gamma-lambda}
\begin{aligned}
\gamma^2
&\;:=\;
(1-\beta)+2\alpha^2(1-\beta)^2
+\sigma^2\beta
+\mu^2\beta(1-\beta),\\
\lambda
&\;:=\;
1-\beta+\beta m_2-\beta^2\mu^2
\;=\;
1-\beta+\beta\sigma^2+\beta\mu^2(1-\beta).
\end{aligned}
\end{equation}
Then the following hold.
\begin{enumerate}[label=\textnormal{(\roman*)}, leftmargin=1.8em]
\item \textbf{Central limit theorem.}
\[
\frac{S_n^{(1)}-n\beta\mu}{\sqrt{n}}
\;\law\;
\mathcal{N}(0,\gamma^2).
\]
\item \textbf{Law of the iterated logarithm.}
The compensated martingale
\begin{equation}
\label{eq:M-onesided}
M_n
\;:=\;
S_n^{(1)}-n\beta\mu
-\alpha(1-\beta)\sum_{i=1}^{n-1}\dfrac{S_i^{(2)}}{i},
\qquad
M_0=0,
\end{equation}
satisfies
\[
\limsup_{n\to\infty}
\frac{M_n}{\sqrt{2n\lambda\log\log n}}
\;=\;
-
\liminf_{n\to\infty}
\frac{M_n}{\sqrt{2n\lambda\log\log n}}
\;=\;
1
\qquad\as
\]
In particular,
\begin{equation}
\label{eq:sn-rate}
\frac{S_n^{(1)}}{n}-\beta\mu
\;=\;
O\Biggl(\sqrt{\frac{\log\log n}{n}}\Biggr)
\qquad\as.
\end{equation}
\end{enumerate}
\end{theorem}

\begin{remark}
\label{rem:gamma-vs-lambda}
The two constants in \eqref{eq:gamma-lambda} play different roles and should
not be confused. The variance $\gamma^2$ is the limiting second moment of
the tree decomposition \eqref{eq:decomp}: it is the correct asymptotic
variance of $n^{-1/2}(S_n^{(1)}-n\beta\mu)$. The constant $\lambda$ is
the limiting increment variance of the compensated martingale $M_n$. The
difference $\gamma^2-\lambda$ is precisely the contribution of the
predictable drift $\alpha(1-\beta)\sum_{i<n}S_i^{(2)}/i$, which is of order
$\sqrt{n}$ in probability (since $\sum_{i<n}(H_{n}-H_i)^2\sim 2n$) and
therefore affects the CLT. When $\beta=0$ and $\mu=0$ one finds
$\gamma^2=1+2\alpha^2$ and $\lambda=1$, in exact agreement with
\cite[Theorem~1.1]{aguechQin2025}. When $\beta=1$ one finds
$\gamma^2=\lambda=\sigma^2$, as expected for i.i.d.\ innovations.
\end{remark}

\begin{proof}[Proof of Theorem~\ref{thm:onesided}]
We follow the strategy of \cite[Theorem~1.1]{aguechQin2025}, with the
additional centering and variance terms produced by the innovations.

\medskip
\noindent\textit{Proof of} (i).
From the decomposition \eqref{eq:decomp}, write
\[
\frac{S_n^{(1)}-n\beta\mu}{\sqrt{n}}
\;=\;
\frac{X_1^{(1)}}{\sqrt{n}}
+\sum_{k=1}^n X_{n,k},
\]
where, for $1\leq k\leq n$, we abbreviate
$d_n(k):=d_n^{(1)}(k)$ and
$\widetilde{S}^{(k)}_{d_n(k)}:=\widetilde{S}^{(k,1)}_{d_n^{(1)}(k)}$,
and set
\[
X_{n,k}
\;=\;
\frac1{\sqrt{n}}
\Bigl(
\widetilde{S}^{(k)}_{d_n(k)}\,X_k^{(2)}
+\gamma_k^{(1)}(\xi_k-\mu)
+\mu\bigl(\gamma_k^{(1)}-\beta\bigr)
\Bigr).
\]
Let
\[
\F_{n,k}
\;:=\;
\sigma\bigl(
X_1^{(1)},\;
(X_j^{(2)})_{j\leq k},\;
(d_n(j))_{j\leq n},\;
(\gamma_j^{(1)})_{j\leq k},\;
(\xi_j)_{j\leq k}
\bigr).
\]
Then $(X_{n,k})_{1\leq k\leq n}$ is a martingale-difference array with
respect to $(\F_{n,k})_{0\leq k\leq n}$. Indeed, conditionally on
$\F_{n,k-1}$, the increment $\widetilde{S}^{(k)}_{d_n(k)}$ is independent
of $X_k^{(2)}$ with conditional mean $d_n(k)\,\alpha$, while
$\E[\gamma_k^{(1)}(\xi_k-\mu)+\mu(\gamma_k^{(1)}-\beta)\mid\F_{n,k-1}]=0$;
the first walker's contribution is centered after subtracting $n\beta\mu$,
and the partner's steps satisfy $\E[X_k^{(2)}]=0$.

Taking also the expectation over $\gamma_k^{(1)}\sim\mathrm{Bernoulli}(\beta)$
(independent of $\F_{n,k-1}$), one gets
\[
n\,\E\bigl[X_{n,k}^2\mid\F_{n,k-1}\bigr]
\;=\;
\bigl(\widetilde{S}^{(k)}_{d_n(k)}\bigr)^2
+\sigma^2\beta
+\mu^2\beta(1-\beta).
\]
where we used $X_k^{(2)}\in\{\pm 1\}$ and independence of the innovation
$\xi_k$. Summing over $k$ and applying Lemma~\ref{lem:avg-second} , we obtain
\begin{align*}
\sum_{k=1}^n
\E\bigl[X_{n,k}^2\mid\F_{n,k-1}\bigr]
&\;\prob\;
(1-\beta)+2\alpha^2(1-\beta)^2
+\sigma^2\beta
+\mu^2\beta(1-\beta)=
\gamma^2.
\end{align*}
It remains to check the conditional Lindeberg condition: for every
$\varepsilon>0$,
\[
\sum_{k=1}^n
\E\bigl[X_{n,k}^2\ind_{\{|X_{n,k}|\geq\varepsilon\}}\mid\F_{n,k-1}\bigr]
\;\prob\;
0.
\]
By \eqref{eq:dmax}, $d_n(k)=O_{\mathbb{P}}(\log n)$, hence
$\widetilde{S}^{(k)}_{d_n(k)}=O_{\mathbb{P}}(\sqrt{\log n})$. The innovations
are square-integrable, so the family
$\{\gamma_k^{(1)}(\xi_k-\mu)^2:k\geq 1\}$ is uniformly integrable. Therefore,
on an event of probability tending to one,
\[
\max_{1\leq k\leq n}|X_{n,k}|
\;\leq\;
C\sqrt{\frac{\log n}{n}}
\;\longrightarrow\;
0.
\]
The indicators $\ind_{\{|X_{n,k}|\geq\varepsilon\}}$ vanish for large $n$
on that event, and the Lindeberg sum tends to zero by dominated convergence.
The martingale central limit theorem
\cite[Corollary~3.1]{hallHeyde1980} (see also
\cite[Proposition~2.1]{aguechQin2025}) yields (i).

\medskip
\noindent\textit{Proof of} (ii).
The process $(M_n)_{n\geq 0}$ defined by \eqref{eq:M-onesided} is a
martingale for $(\F_n)$ by \eqref{eq:cond-onesided}. Its increment variance
is
\begin{align*}
\E\bigl[(M_{n+1}-M_n)^2\mid\F_n\bigr]
&\;=\;
\Var\bigl(X_{n+1}^{(1)}\mid\F_n\bigr)\\
&\;=\;
\E\bigl[(X_{n+1}^{(1)})^2\mid\F_n\bigr]
-\bigl(\E[X_{n+1}^{(1)}\mid\F_n]\bigr)^2.
\end{align*}
A direct expansion, using $X_n^{(2)}\in\{\pm 1\}$, gives
\[
\E\bigl[(X_{n+1}^{(1)})^2\mid\F_n\bigr]
\;=\;
(1-\beta)+\beta m_2
\]
and, by \eqref{eq:cond-onesided},
\begin{align*}
\bigl(\E[X_{n+1}^{(1)}\mid\F_n]\bigr)^2
&\;=\;
\Bigl(\alpha(1-\beta)\frac{S_n^{(2)}}{n}+\beta\mu\Bigr)^2\\
&\;=\;
\alpha^2(1-\beta)^2\frac{(S_n^{(2)})^2}{n^2}
+2\beta\mu\alpha(1-\beta)\frac{S_n^{(2)}}{n}
+\beta^2\mu^2.
\end{align*}
Subtracting the expanded square from the second moment produces
\begin{equation}
\label{eq:inc-var}
\begin{aligned}
\E\bigl[(M_{n+1}-M_n)^2\mid\F_n\bigr]
&\;=\;
(1-\beta)+\beta m_2
-\Bigl(\alpha(1-\beta)\frac{S_n^{(2)}}{n}+\beta\mu\Bigr)^2\\
&\;=\;
1-\beta+\beta m_2-\beta^2\mu^2
-\alpha^2(1-\beta)^2\frac{(S_n^{(2)})^2}{n^2}
-2\beta\mu\alpha(1-\beta)\frac{S_n^{(2)}}{n}.
\end{aligned}
\end{equation}
Since $S_n^{(2)}/n\to 0$ almost surely (ordinary SLLN for the simple
symmetric random walk), the last two terms vanish almost surely after Ces\`aro
averaging, and
\[
\frac{\langle M\rangle_n}{n}
\;=\;
\frac1n\sum_{i=0}^{n-1}
\E\bigl[(M_{i+1}-M_i)^2\mid\F_i\bigr]
\;\asconv\;
\lambda.
\]
The increments of $M$ are (conditionally) square-integrable with uniformly
integrable squares as soon as $\xi_1$ has a finite second moment. The
martingale law of the iterated logarithm
\cite[Corollary~4.1, Theorem~4.8]{hallHeyde1980} therefore yields the claimed LIL for
$M_n$.

To pass from $M_n$ to $S_n^{(1)}$, observe that
\[
\frac{S_n^{(1)}}{n}-\beta\mu
\;=\;
\frac{M_n}{n}
+\frac{\alpha(1-\beta)}{n}\sum_{i=1}^{n-1}\frac{S_i^{(2)}}{i}.
\]
The first term is $O(\sqrt{(\log\log n)/n})$ almost surely by the LIL just
proved. For the second term, Abel summation gives
\[
\sum_{i=1}^{n-1}\frac{S_i^{(2)}}{i}
\;=\;
\sum_{i=1}^{n-1}(H_{n-1}-H_{i-1})X_i^{(2)},
\]
and $\sum_{i<n}(H_{n-1}-H_{i-1})^2\sim 2n$. The law of the iterated
logarithm for weighted sums of independent random variables
\cite[Theorem~1]{laiWei1982} therefore yields
\[
\sum_{i=1}^{n-1}\frac{S_i^{(2)}}{i}
\;=\;
O\bigl(\sqrt{n\log\log n}\bigr)
\qquad\as,
\]
hence
\[
\frac{\alpha(1-\beta)}{n}\sum_{i=1}^{n-1}\frac{S_i^{(2)}}{i}
\;=\;
O\Biggl(\sqrt{\frac{\log\log n}{n}}\Biggr)
\qquad\as.
\]
Adding the two almost-sure bounds yields \eqref{eq:sn-rate}: no
independence between $M_n$ and the partner's weighted sum is required
for the rate. As in \cite{aguechQin2025}, a sharp LIL for $S_n^{(1)}$
itself that is, the exact value of
$\limsup_n|S_n^{(1)}-n\beta\mu|/\sqrt{2n\log\log n}$ would require
controlling that dependence; we do not identify the optimal constant
here. We do not claim this: we only prove the LIL for $M_n$ and the
rate~\eqref{eq:sn-rate} for $S_n^{(1)}$.
\end{proof}

\subsection{Two-sided interaction}
\label{sec:twosided}
We return to the general dynamics \eqref{eq:dynamics}. The conditional means
\eqref{eq:cond-mean-intro} suggest that each walker is attracted towards a
deterministic speed, while the fluctuations remain coupled through the
thinned reinforcements $\alpha_i(1-\beta_i)$. Those speeds are not simply
the innovation drifts $\beta_i\mu_i$: a linear drift of the partner is
copied with intensity $\alpha_i(1-\beta_i)$. The next theorem identifies
the resulting fixed point.

\begin{theorem}
\label{thm:lln}
Write $\rho_i:=\alpha_i(1-\beta_i)$ and assume
$\rho_1\rho_2\neq 1$. Almost surely,
\[
\lim_{n\to\infty}\frac{S_n^{(1)}}{n}
\;=\;
\nu_1,
\qquad
\lim_{n\to\infty}\frac{S_n^{(2)}}{n}
\;=\;
\nu_2,
\]
where
\begin{equation}
\label{eq:nu-speed}
\begin{aligned}
\nu_1
&\;=\;
\frac{\beta_1\mu_1+\rho_1\beta_2\mu_2}{1-\rho_1\rho_2},\\
\nu_2
&\;=\;
\frac{\beta_2\mu_2+\rho_2\beta_1\mu_1}{1-\rho_1\rho_2}.
\end{aligned}
\end{equation}
Equivalently, $(\nu_1,\nu_2)$ is the unique solution of
$\nu_1=\beta_1\mu_1+\rho_1\nu_2$ and $\nu_2=\beta_2\mu_2+\rho_2\nu_1$.
The denominator $1-\rho_1\rho_2=1-\lambda_{\alpha,\beta}^2$ vanishes only
in the closed unit-memory case $\beta_1=\beta_2=0$ and $|\alpha_1\alpha_2|=1$,
which is treated in \cite{aguechQin2025}.
\end{theorem}

\begin{remark}
\label{rem:nu-not-betamu}
One has $\nu_i=\beta_i\mu_i$ if the innovations are centered, or if one of
the thinned reinforcements vanishes (in particular in the one-sided
 setting of Section~\ref{sec:onesided}). In general the copy mechanism
transmits the partner's drift. For instance, if
$\alpha_1=\alpha_2=\beta_1=\beta_2=\tfrac12$ and $\mu_1=\mu_2=1$, then
$\nu_1=\nu_2=\tfrac23$, not $\tfrac12$.
\end{remark}

\begin{proof}
Define the compensated processes
\begin{align*}
M_n^{(1)}
&\;:=\;
S_n^{(1)}-n\beta_1\mu_1
-\alpha_1(1-\beta_1)\sum_{i=1}^{n-1}\frac{S_i^{(2)}}{i},\\
M_n^{(2)}
&\;:=\;
S_n^{(2)}-n\beta_2\mu_2
-\alpha_2(1-\beta_2)\sum_{i=1}^{n-1}\frac{S_i^{(1)}}{i}.
\end{align*}
Both are martingales by \eqref{eq:cond-mean-intro}. The same computation as in
\eqref{eq:inc-var}, using only the finiteness of $m_{2,1}$ and $m_{2,2}$,
shows that the predictable quadratic variations satisfy
$\langle M^{(i)}\rangle_n=O(n)$ almost surely. The strong law for
martingales \cite[Theorem~2.18]{hallHeyde1980} therefore yields
$M_n^{(i)}/n\to 0$ almost surely. Writing $s_n^{(i)}=S_n^{(i)}/n$ we
obtain the linear system
\begin{equation}
\label{eq:lln-system}
\begin{aligned}
s_n^{(1)}
&\;=\;
\beta_1\mu_1
+\alpha_1(1-\beta_1)\,\frac1n\sum_{i=1}^{n-1}s_i^{(2)}
+o(1),\\
s_n^{(2)}
&\;=\;
\beta_2\mu_2
+\alpha_2(1-\beta_2)\,\frac1n\sum_{i=1}^{n-1}s_i^{(1)}
+o(1),
\end{aligned}
\end{equation}
almost surely. The pair $(\nu_1,\nu_2)$ is the unique fixed point of this
linear scheme. Set $\varepsilon_n^{(i)}:=s_n^{(i)}-\nu_i$. Then
\begin{align*}
\varepsilon_n^{(1)}
&\;=\;
\rho_1\,\frac1n\sum_{i=1}^{n-1}\varepsilon_i^{(2)}+o(1),\\
\varepsilon_n^{(2)}
&\;=\;
\rho_2\,\frac1n\sum_{i=1}^{n-1}\varepsilon_i^{(1)}+o(1),
\end{align*}
and therefore
\[
\varepsilon_n^{(1)}
\;=\;
\rho_1\rho_2\,\frac1n\sum_{i=1}^{n-1}\overline{\varepsilon}_i^{(1)}+o(1),
\]
where $\overline{\varepsilon}_i^{(1)}$ is a Ces\`aro mean of
$(\varepsilon_k^{(1)})_{k<i}$. The product satisfies
$|\rho_1\rho_2|=|\alpha_1\alpha_2|(1-\beta_1)(1-\beta_2)<1$ except in the
closed unit-memory case already excluded. Write
$\varepsilon_n^{(1)}=\rho_1\rho_2\,\frac1n\sum_{i<n}\overline{\varepsilon}_i^{(1)}+r_n$
with $r_n\to 0$. Fix $\eta>0$ and choose $N$ so that $|r_n|\le\eta$ for
all $n\ge N$. Then, for $n\ge N$,
\[
|\varepsilon_n^{(1)}|
\;\le\;
|\rho_1\rho_2|\,\max_{i<n}|\varepsilon_i^{(1)}|+\eta.
\]
Let $\varphi_n:=\max_{k\le n}|\varepsilon_k^{(1)}|$. The previous display yields
$\varphi_n\le\max\bigl(\varphi_{N-1},\,|\rho_1\rho_2|\varphi_n+\eta\bigr)$. If the maximum is
attained after time $N-1$, then
$\varphi_n\le|\rho_1\rho_2|\varphi_n+\eta$, hence
$\varphi_n\le\eta/(1-|\rho_1\rho_2|)$. Therefore
\[
\sup_n|\varepsilon_n^{(1)}|
\;\le\;
\max\Bigl(\varphi_{N-1},\,\frac{\eta}{1-|\rho_1\rho_2|}\Bigr)
\;<\;\infty,
\]
so the limsup $Z:=\limsup_n|\varepsilon_n^{(1)}|$ is \emph{finite}. Passing to the
limit along a subsequence realizing the limsup and letting $\eta\downarrow 0$
gives $Z\le|\rho_1\rho_2|Z$, hence $Z=0$. The same argument yields
$\varepsilon_n^{(2)}\to 0$. When $\beta_1=\beta_2=0$ one
has $\nu_1=\nu_2=0$ as soon as $|\alpha_1\alpha_2|<1$, in agreement with
\cite{aguechQin2025}.
\end{proof}

We next identify the empirical second moments of the steps. These limits feed
the asymptotic variances of the fluctuation theorems.

\begin{lemma}
\label{lem:emp-second}
Assume that $\xi_1^{(1)}$ and $\xi_1^{(2)}$ have finite second moments and
that $\beta_1+\beta_2\neq 0$. Then, almost surely,
\[
\lim_{n\to\infty}\frac1n\sum_{k=1}^n\bigl(X_k^{(1)}\bigr)^2
\;=\;
a_1,
\qquad
\lim_{n\to\infty}\frac1n\sum_{k=1}^n\bigl(X_k^{(2)}\bigr)^2
\;=\;
a_2,
\]
where
\begin{equation}
\label{eq:a1a2}
a_1
\;=\;
\frac{\beta_1 m_{2,1}+(1-\beta_1)\beta_2 m_{2,2}}{\beta_1+\beta_2-\beta_1\beta_2},
\qquad
a_2
\;=\;
\frac{\beta_2 m_{2,2}+(1-\beta_2)\beta_1 m_{2,1}}{\beta_1+\beta_2-\beta_1\beta_2}.
\end{equation}
\end{lemma}

\begin{remark}
The case $\beta_1=\beta_2=0$ is the closed model of \cite{aguechQin2025},
in which $X_n^{(i)}\in\{\pm 1\}$ and therefore $a_1=a_2=1$. The
denominator $\beta_1+\beta_2-\beta_1\beta_2=1-(1-\beta_1)(1-\beta_2)$ is the
probability that, in a given generation of the pair of trees, at least one
innovation occurs; it is the natural mass that makes the linear system for
$(a_1,a_2)$ invertible.
\end{remark}

\begin{proof}[Proof of Lemma~\ref{lem:emp-second}]
Set $A_n=\sum_{k=1}^n (X_k^{(1)})^2$ and
$B_n=\sum_{k=1}^n (X_k^{(2)})^2$, and write
$\overline{A}_n:=A_n/n$, $\overline{B}_n:=B_n/n$. From \eqref{eq:dynamics},
\begin{equation}
\label{eq:second-rec}
\E\bigl[(X_{n+1}^{(1)})^2\mid\F_n\bigr]
\;=\;
\beta_1 m_{2,1}+(1-\beta_1)\,\beta_n,
\end{equation}
and symmetrically for the second walker. Taking expectations,
\begin{equation}
\label{eq:second-mean}
\E\bigl[(X_{n+1}^{(1)})^2\bigr]
\;=\;
\beta_1 m_{2,1}+(1-\beta_1)\,\frac1n\sum_{k=1}^n\E\bigl[(X_k^{(2)})^2\bigr].
\end{equation}
The pair $(a_1,a_2)$ is the unique fixed point of the averaged map
obtained by passing to the limit in \eqref{eq:second-mean}. Writing
$e_n:=\E[\alpha_n]$ and $f_n:=\E[\beta_n]$, the linear scheme
$e_{n+1}=\frac{n}{n+1}e_n+\frac1{n+1}\bigl(\beta_1 m_{2,1}+(1-\beta_1)f_n\bigr)$
(and its counterpart for $f_{n+1}$) is bounded since $m_{2,i}<\infty$,
and Ces\`aro summation yields $e_n\to a_1$, $f_n\to a_2$.

To upgrade this to an almost-sure statement, define the martingales
\begin{align*}
V_n
&\;=\;
A_n-\beta_1 m_{2,1}\,n
-(1-\beta_1)\sum_{k=1}^{n-1}\overline{B}_k,\\
W_n
&\;=\;
B_n-\beta_2 m_{2,2}\,n
-(1-\beta_2)\sum_{k=1}^{n-1}\overline{A}_k,
\end{align*}
with the convention that empty sums vanish.
If the innovations have a finite fourth moment, the increments of $V$ and
$W$ are square-integrable with uniformly bounded conditional variances, so
$\sum n^{-2}\E[(\Delta V_{n+1})^2]<\infty$ and the martingale strong law
\cite[Theorem~2.18]{hallHeyde1980} yields $V_n/n\to 0$ and $W_n/n\to 0$
almost surely. If only second moments are assumed, truncate $\xi_k^{(i)}$
at a large level $L$: the truncated squares are bounded, hence the previous
case applies, while the error is controlled by Lemma~\ref{lem:degrees}.
Writing $\delta_j^{(i)}=(\xi_j^{(i)})^2\ind_{\{|\xi_j^{(i)}|>L\}}$ and using
\eqref{eq:decomp}.
Instead, Lemma~\ref{lem:degrees} yields the bound
\[
\frac1n\sum_{j=1}^n \delta_j^{(i)}\bigl(1+d_n^{(i)}(j)+d_n^{(3-i)}(j)\bigr),
\]
which tends to $0$ in the mean as $L\to\infty$, since
$(\xi_1^{(i)})^2$ is integrable and
$\tfrac1n\sum_j d_n^{(\ell)}(j)\to 1-\beta_\ell$.

Thus, almost surely,
\[
\alpha_n
\;=\;
\beta_1 m_{2,1}+(1-\beta_1)\,\overline{\beta}_{n-1}+o(1),
\qquad
\beta_n
\;=\;
\beta_2 m_{2,2}+(1-\beta_2)\,\overline{\alpha}_{n-1}+o(1),
\]
where $\overline{\alpha}_n$ and $\overline{\beta}_n$ are the Ces\`aro
means. Let $a=\liminf\alpha_n$, $A=\limsup\alpha_n$,
$b=\liminf\beta_n$ and $B=\limsup\beta_n$. The Ces\`aro means lie
between liminf and limsup, so
\begin{align*}
A
&\;\leq\;
\beta_1 m_{2,1}+(1-\beta_1)B,
\qquad
a
\;\geq\;
\beta_1 m_{2,1}+(1-\beta_1)b,\\
B
&\;\leq\;
\beta_2 m_{2,2}+(1-\beta_2)A,
\qquad
b
\;\geq\;
\beta_2 m_{2,2}+(1-\beta_2)a.
\end{align*}
Substituting the bound for $B$ into that for $A$ yields
\[
A\bigl(1-(1-\beta_1)(1-\beta_2)\bigr)
\;\leq\;
\beta_1 m_{2,1}+(1-\beta_1)\beta_2 m_{2,2}.
\]
The prefactor is $\beta_1+\beta_2-\beta_1\beta_2>0$, hence $A\leq a_1$.
The matching lower bounds give $a\geq a_1$. Therefore
$\alpha_n\to a_1$ almost surely, and likewise $\beta_n\to a_2$.
\end{proof}

The next lemma records the asymptotic conditional variances of the natural
martingale coordinates. Throughout we assume $\alpha_1\alpha_2>0$ and
$\alpha_2(1-\beta_2)\neq 0$, and we write
$r:=r_{\alpha,\beta}$ and $\lambda:=\lambda_{\alpha,\beta}$ for brevity.
Set
\begin{equation}
\label{eq:xy-coord}
x_n
\;:=\;
S_n^{(1)}+r\,S_n^{(2)},
\qquad
y_n
\;:=\;
S_n^{(1)}-r\,S_n^{(2)},
\end{equation}
and
\begin{equation}
\label{eq:eps-xy}
\varepsilon_{n+1}^{(x)}
\;:=\;
x_{n+1}-\E[x_{n+1}\mid\F_n],
\qquad
\varepsilon_{n+1}^{(y)}
\;:=\;
y_{n+1}-\E[y_{n+1}\mid\F_n].
\end{equation}
Before stating the limits we introduce the auxiliary constants that enter
them. Write
\begin{equation}
\label{eq:v1v2}
v_1
\;:=\;
(1-\beta_1)a_2+\beta_1 m_{2,1},
\qquad
v_2
\;:=\;
(1-\beta_2)a_1+\beta_2 m_{2,2},
\end{equation}
for the almost-sure limits of $\E[(X_{n+1}^{(i)})^2\mid\F_n]$ given by
Lemma~\ref{lem:emp-second}. Given $\F_n$, the increments
$X_{n+1}^{(1)}$ and $X_{n+1}^{(2)}$ are conditionally independent given $\F_n$ (they are built
from disjoint independent coins), so
$\E[X_{n+1}^{(1)}X_{n+1}^{(2)}\mid\F_n]
=\E[X_{n+1}^{(1)}\mid\F_n]\,\E[X_{n+1}^{(2)}\mid\F_n]$
exactly. The four-regime expansion of the product is
\begin{align*}
\E\bigl[X_{n+1}^{(1)}X_{n+1}^{(2)}\mid\F_n\bigr]
&\;=\;
\beta_1\beta_2\mu_1\mu_2
+\alpha_1(1-\beta_1)\beta_2\mu_2\,\frac{S_n^{(2)}}{n}
+\alpha_2(1-\beta_2)\beta_1\mu_1\,\frac{S_n^{(1)}}{n}\\
&\qquad
+\alpha_1\alpha_2(1-\beta_1)(1-\beta_2)\,\frac{S_n^{(1)}}{n}\,\frac{S_n^{(2)}}{n},
\end{align*}
which is precisely the product of the two conditional means. After
Theorem~\ref{thm:lln} one therefore has
\begin{equation}
\label{eq:kappa}
\kappa
\;:=\;
\lim_{n\to\infty}
\E\bigl[X_{n+1}^{(1)}X_{n+1}^{(2)}\mid\F_n\bigr]
\;=\;
\nu_1\nu_2.
\end{equation}
The identity $\nu_1=\beta_1\mu_1+\alpha_1(1-\beta_1)\nu_2$ (and its
counterpart) is what collapses the four-regime polynomial to
$\nu_1\nu_2$. In particular,
$\Cov(X_{n+1}^{(1)},X_{n+1}^{(2)}\mid\F_n)=0$
identically, and $\kappa$ is merely the product of the (non-centred)
conditional means. When $\beta_1=\beta_2=0$ one has $\nu_1=\nu_2=0$ and
$\kappa=0$, as in \cite[Lemma~3.2]{aguechQin2025}.

\begin{lemma}
\label{lem:cond-var}
Almost surely,
\begin{align}
\lim_{n\to\infty}
\E\bigl[(\varepsilon_{n+1}^{(x)})^2\mid\F_n\bigr]
&\;=\;
L_x,
\label{eq:Lx}\\
\lim_{n\to\infty}
\E\bigl[(\varepsilon_{n+1}^{(y)})^2\mid\F_n\bigr]
&\;=\;
L_y,
\label{eq:Ly}\\
\lim_{n\to\infty}
\E\bigl[\varepsilon_{n+1}^{(x)}\varepsilon_{n+1}^{(y)}\mid\F_n\bigr]
&\;=\;
L_{xy},
\label{eq:Lxy}
\end{align}
where
\begin{align*}
L_x
&\;=\;
L_y
\;=\;
\bigl(v_1-\nu_1^2\bigr)+r^2\bigl(v_2-\nu_2^2\bigr),\\[0.4em]
L_{xy}
&\;=\;
\bigl(v_1-\nu_1^2\bigr)-r^2\bigl(v_2-\nu_2^2\bigr).
\end{align*}
\end{lemma}

\begin{proof}
The conditional-mean map of \eqref{eq:cond-mean-intro} is the linear operator
\[
(s^{(1)},s^{(2)})
\;\longmapsto\;
\bigl(\alpha_1(1-\beta_1)\,s^{(2)},\;
\alpha_2(1-\beta_2)\,s^{(1)}\bigr),
\]
with matrix $\bigl(\begin{smallmatrix}0&\alpha_1(1-\beta_1)\\ \alpha_2(1-\beta_2)&0\end{smallmatrix}\bigr)$.
Its eigenvalues are $\pm\lambda$, and the choice \eqref{eq:r-ab} of $r$
makes $(1,r)$ and $(1,-r)$ corresponding eigenvectors:
$\alpha_1(1-\beta_1)=\lambda r$ and $r\alpha_2(1-\beta_2)=\lambda$.
Consequently,
\begin{equation}
\label{eq:xy-cond}
\begin{aligned}
\E[x_{n+1}\mid\F_n]
&\;=\;
\Bigl(1+\frac{\lambda}{n}\Bigr)x_n
+\beta_1\mu_1+r\beta_2\mu_2,\\
\E[y_{n+1}\mid\F_n]
&\;=\;
\Bigl(1-\frac{\lambda}{n}\Bigr)y_n
+\beta_1\mu_1-r\beta_2\mu_2.
\end{aligned}
\end{equation}
(The constant terms are the innovation drifts. After centering the
eigen-coordinates by the speeds $n(\nu_1\pm r\nu_2)$ of
Theorem~\ref{thm:lln}, the fixed-point identities
$(1-\lambda)(\nu_1+r\nu_2)=\beta_1\mu_1+r\beta_2\mu_2$ and
$(1+\lambda)(\nu_1-r\nu_2)=\beta_1\mu_1-r\beta_2\mu_2$ cancel them
exactly, so the Gamma-normalised processes below are martingales.)
In particular,
\begin{equation}
\label{eq:eps-as-X}
\varepsilon_{n+1}^{(x)}
\;=\;
\bigl(X_{n+1}^{(1)}-\E[X_{n+1}^{(1)}\mid\F_n]\bigr)
+r\bigl(X_{n+1}^{(2)}-\E[X_{n+1}^{(2)}\mid\F_n]\bigr),
\end{equation}
and likewise for $\varepsilon_{n+1}^{(y)}$ with $r$ replaced by $-r$.
Therefore
\begin{align*}
\E\bigl[(\varepsilon_{n+1}^{(x)})^2\mid\F_n\bigr]
&\;=\;
\Var(X_{n+1}^{(1)}\mid\F_n)
+r^2\Var(X_{n+1}^{(2)}\mid\F_n)
+2r\,\Cov(X_{n+1}^{(1)},X_{n+1}^{(2)}\mid\F_n),
\end{align*}
and the formulae for $\varepsilon^{(y)}$ and the product follow by
replacing $r$ with $-r$. From \eqref{eq:second-rec} and
Lemma~\ref{lem:emp-second},
\[
\E\bigl[(X_{n+1}^{(1)})^2\mid\F_n\bigr]
\;\asconv\;
v_1,
\qquad
\E\bigl[(X_{n+1}^{(2)})^2\mid\F_n\bigr]
\;\asconv\;
v_2,
\]
while Theorem~\ref{thm:lln} gives
$\E[X_{n+1}^{(i)}\mid\F_n]\to\nu_i$. Because the two increments are
conditionally independent given $\F_n$, the covariance vanishes
identically and $\kappa=\nu_1\nu_2$. Subtracting the squared
conditional means then gives
\[
\Var(X_{n+1}^{(i)}\mid\F_n)
\;\asconv\;
v_i-\nu_i^2,
\qquad
\Cov(X_{n+1}^{(1)},X_{n+1}^{(2)}\mid\F_n)
\;=\;
0.
\]
Substituting these limits into the expansion of
$\E[(\varepsilon_{n+1}^{(x)})^2\mid\F_n]$ produces
\[
L_x
\;=\;
\bigl(v_1-\nu_1^2\bigr)+r^2\bigl(v_2-\nu_2^2\bigr).
\]
The same substitution with $r$ replaced by $-r$ yields $L_y=L_x$.
For the product,
\[
\E\bigl[\varepsilon_{n+1}^{(x)}\varepsilon_{n+1}^{(y)}\mid\F_n\bigr]
\;=\;
\Var(X_{n+1}^{(1)}\mid\F_n)
-r^2\Var(X_{n+1}^{(2)}\mid\F_n),
\]
hence
$L_{xy}=(v_1-\nu_1^2)-r^2(v_2-\nu_2^2)$.
When
$\beta_1=\beta_2=0$ one has $v_1=v_2=1$, $\kappa=0$ and
$L_x=L_y=1+r^2=1+\alpha_1/\alpha_2$,
$L_{xy}=1-r^2=1-\alpha_1/\alpha_2$, in agreement with
\cite[Lemma~3.2]{aguechQin2025}. They are stated here under $\alpha_1\alpha_2>0$
(so that $r^2\ge 0$ and $L_x,L_y,L_{xy}$ are real); the repulsive
case $\alpha_1\alpha_2<0$ is treated in Theorem~\ref{thm:repulsive}. The factors $(1\pm\lambda)^2$ and
$1-\lambda^2$ appear later, in the Robbins--Monro weights
\eqref{eq:eta-pi} used to assemble $\Lambda_1$; they are not part of
the raw increment limits.
\end{proof}

To assemble the Gaussian variances we use two families of Gamma weights,
kept distinct from the innovation rates $\beta_i$ and from the innovation
indicators $\gamma_n^{(i)}$. The rising Pochhammer weights
\begin{equation}
\label{eq:an-gamma}
a_n(\mu)
\;:=\;
\frac{\Gamma(n+\mu)}{\Gamma(n)},
\qquad
a_n(\mu)
\;\sim\;
n^\mu,
\end{equation}
satisfy the exact recurrence
$a_{n+1}(\mu)=(1+\mu/n)\,a_n(\mu)$. They normalise the eigen-coordinates
$(x_n,y_n)$ below. The associated Robbins--Monro weights, following
\cite[(19)]{aguechQin2025}, are
\begin{equation}
\label{eq:eta-pi}
\eta_n(\mu)
\;:=\;
\frac{1+\mu}{n+1},
\qquad
\pi_n(\mu)
\;:=\;
\frac{\Gamma(n-\mu)}{\Gamma(1-\mu)\,\Gamma(n+1)},
\end{equation}
so that $\pi_n(\mu)\sim n^{-(1+\mu)}/\Gamma(1-\mu)$ and
$n\,a_n(\mu)\,\pi_n(\mu)\to 1/\Gamma(1-\mu)$. The discrete kernel constants
are then
\begin{equation}
\label{eq:Cpm}
\begin{aligned}
C_+(\lambda)
&\;:=\;
\lim_{n\to\infty}
(n+1)\pi_{n+1}(\lambda)^2
\sum_{j=1}^n
\Biggl(\frac{\eta_j(\lambda)}{\pi_{j+1}(\lambda)}\Biggr)^2
\;=\;
\frac{(1+\lambda_{\alpha,\beta})^2}{1+2\lambda_{\alpha,\beta}},\\[0.4em]
C_-(\lambda)
&\;:=\;
\lim_{n\to\infty}
(n+1)\pi_{n+1}(-\lambda)^2
\sum_{j=1}^n
\Biggl(\frac{\eta_j(-\lambda)}{\pi_{j+1}(-\lambda)}\Biggr)^2
\;=\;
\frac{(1-\lambda_{\alpha,\beta})^2}{1-2\lambda_{\alpha,\beta}},\\[0.4em]
C_\pm(\lambda)
&\;:=\;
\lim_{n\to\infty}
(n+1)\pi_{n+1}(\lambda)\pi_{n+1}(-\lambda)
\sum_{j=1}^n
\frac{\eta_j(\lambda)\eta_j(-\lambda)}
{\pi_{j+1}(\lambda)\pi_{j+1}(-\lambda)}
\;=\;
1-\lambda_{\alpha,\beta}^2.
\end{aligned}
\end{equation}
(The identities hold for $|\lambda_{\alpha,\beta}|<1/2$ in the first two
lines, and for $|\lambda_{\alpha,\beta}|\neq 1/2$ after analytic
continuation in the third. They remain valid for purely imaginary
$\lambda_{\alpha,\beta}$, since then $1\pm 2\lambda_{\alpha,\beta}\neq 0$.
If $\lambda_{\alpha,\beta}=\mathrm{i}\theta$ with $\theta\in\R$, one has
the conjugation identities
$C_-(\mathrm{i}\theta)=\overline{C_+(\mathrm{i}\theta)}$ and
$C_\pm(\mathrm{i}\theta)=1+\theta^2\in\R$.) Set
\begin{equation}
\label{eq:Lambda1}
\Lambda_1
\;:=\;
\frac14
\Biggl(
\frac{L_x}{1-2\lambda_{\alpha,\beta}}
+\frac{L_y}{1+2\lambda_{\alpha,\beta}}
+2\,L_{xy}
\Biggr).
\end{equation}
The factor $1/4$ appears because $S_n^{(1)}=(x_n+y_n)/2$. The
denominators are the Gamma-kernel limits for the coordinates $x_n$
(weight $a_n(\lambda)\sim n^{\lambda}$) and $y_n$ (weight
$a_n(-\lambda)\sim n^{-\lambda}$): equivalently,
\[
\Lambda_1
\;=\;
\frac14
\Biggl(
\frac{C_-(\lambda_{\alpha,\beta})}{(1-\lambda_{\alpha,\beta})^2}\,L_x
+\frac{C_+(\lambda_{\alpha,\beta})}{(1+\lambda_{\alpha,\beta})^2}\,L_y
+2\,\frac{C_\pm(\lambda_{\alpha,\beta})}{1-\lambda_{\alpha,\beta}^2}\,L_{xy}
\Biggr).
\]
When $\beta_1=\beta_2=0$, one has $L_x=L_y=1+\alpha_1/\alpha_2$ and
$L_{xy}=1-\alpha_1/\alpha_2$, and \eqref{eq:Lambda1} reduces to the
variance of \cite[(31)]{aguechQin2025}.

The following unified theorem is the finite-variance counterpart of the phase
diagram of \cite[Theorem~1.2]{aguechQin2025}. The argument is the martingale scheme of
that paper, transferred to the thinned interaction: multiplicative
normalisation by the Gamma prefactors \eqref{eq:an-gamma}, convergence of
the predictable quadratic variations via Lemma~\ref{lem:cond-var} and
\eqref{eq:Cpm}, and a Lindeberg check based on the logarithmic maximal
degree \eqref{eq:dmax}. The spectrum of the interaction is
$\{\lambda_{\alpha,\beta},-\lambda_{\alpha,\beta}\}$ rather than
$\{\lambda_\alpha,-\lambda_\alpha\}$.

\begin{theorem}
\label{thm:unified}
Assume $\alpha_1\alpha_2>0$. The asymptotic behaviour of $S_n^{(1)}$ is
governed by the effective memory $\lambda_{\alpha,\beta}\in[-1,1]$. Write
$\nu_1,\nu_2$ for the speeds of Theorem~\ref{thm:lln}. The
following regimes hold.
\begin{enumerate}[label=\textnormal{(\roman*)}, leftmargin=1.8em]
\item \textbf{Diffusive regime}
$\bigl(|\lambda_{\alpha,\beta}|<1/2\bigr)$. We have
\[
\frac{S_n^{(1)}-n\nu_1}{\sqrt{n}}
\;\law\;
\mathcal{N}(0,\Lambda_1),
\]
where $\Lambda_1$ is given by \eqref{eq:Lambda1}.
\item \textbf{Critical regime}
$\bigl(|\lambda_{\alpha,\beta}|=1/2\bigr)$.
If $\lambda_{\alpha,\beta}=1/2$, then
\[
\frac{S_n^{(1)}-n\nu_1}{\sqrt{n\log n}}
\;\law\;
\mathcal{N}\Bigl(0,\tfrac{L_x}{4}\Bigr).
\]
If $\lambda_{\alpha,\beta}=-1/2$, the same normalisation yields
\[
\frac{S_n^{(1)}-n\nu_1}{\sqrt{n\log n}}
\;\law\;
\mathcal{N}\Bigl(0,\tfrac{L_y}{4}\Bigr).
\]
Here $L_x$ and $L_y$ are given in Lemma~\ref{lem:cond-var}. The
logarithmic factor is produced by the eigen-coordinate whose Gamma weight
is of index $\pm 1/2$: $x_n$ when $\lambda_{\alpha,\beta}=1/2$, and
$y_n$ when $\lambda_{\alpha,\beta}=-1/2$.
\item \textbf{Superdiffusive regime}
$\bigl(|\lambda_{\alpha,\beta}|>1/2\bigr)$. Write
$\lambda=\lambda_{\alpha,\beta}$. There exists a non-degenerate
random variable $W$ such that
\[
\lim_{n\to\infty}
\frac{S_n^{(1)}-n\nu_1}{n^{|\lambda|}}
\;=\;
\sgn(\alpha_2)\,r_{\alpha,\beta}
\lim_{n\to\infty}
\frac{S_n^{(2)}-n\nu_2}{n^{|\lambda|}}
\;=\;
W
\qquad\as.
\]
If $\tfrac12<|\lambda|<1$, the fluctuations are Gaussian:
\[
n^{|\lambda|-1/2}
\Biggl(
\frac{S_n^{(1)}-n\nu_1}{n^{|\lambda|}}-W
\Biggr)
\;\law\;
\mathcal{N}(0,\sigma_s^2),
\]
where, with $L_x,L_y$ as in Lemma~\ref{lem:cond-var},
\begin{equation}
\label{eq:sigma-s}
\sigma_s^2
\;=\;
\begin{cases}
\dfrac14\Biggl(\dfrac{L_x}{2\lambda-1}+\dfrac{L_y}{2\lambda+1}\Biggr),
& \text{if }\lambda\in\bigl(\tfrac12,1\bigr),\\[1.1em]
\dfrac14\Biggl(\dfrac{L_y}{2|\lambda|-1}+\dfrac{L_x}{2|\lambda|+1}\Biggr),
& \text{if }\lambda\in\bigl(-1,-\tfrac12\bigr).
\end{cases}
\end{equation}
The two summands are the contributions of the dominant eigen-coordinate
(tail of the convergent martingale) and of the decaying one, as in
\cite[Theorem~1.3]{aguechQin2025}. When $\beta_1=\beta_2=0$ one has
$L_x=L_y=1+\alpha_1/\alpha_2$ and
$\sigma_s^2=(1+\alpha_1/\alpha_2)\,|\lambda|/(4\lambda^2-1)$, which is
the variance of that theorem. The endpoint $|\lambda|=1$ occurs only
for $\beta_1=\beta_2=0$ and is the mixture limit of
\cite[Theorem~1.3]{aguechQin2025}.
\end{enumerate}
The analogous statements for $S_n^{(2)}$ are obtained by exchanging the
indices $1$ and $2$.
\end{theorem}

\begin{proof}
Write $\lambda=\lambda_{\alpha,\beta}$ and $r=r_{\alpha,\beta}$, and let
$x_n$, $y_n$ be as in \eqref{eq:xy-coord}. Centre the eigen-coordinates by
\[
\widetilde{x}_n
\;:=\;
x_n-n(\nu_1+r\nu_2),
\qquad
\widetilde{y}_n
\;:=\;
y_n-n(\nu_1-r\nu_2).
\]
The Gamma-normalised processes
\begin{equation}
\label{eq:Npm}
\begin{aligned}
N_n^{+}
&\;:=\;
\frac{\widetilde{x}_n}{a_n(\lambda)}
\;=\;
\frac{\Gamma(n)}{\Gamma(n+\lambda)}\,\widetilde{x}_n,\\
N_n^{-}
&\;:=\;
\frac{\widetilde{y}_n}{a_n(-\lambda)}
\;=\;
\frac{\Gamma(n)}{\Gamma(n-\lambda)}\,\widetilde{y}_n
\end{aligned}
\end{equation}
are martingales. Indeed, the identities \eqref{eq:xy-cond} and the
recurrence $a_{n+1}(\mu)=(1+\mu/n)\,a_n(\mu)$, that is
\[
\frac{\Gamma(n+1+\mu)}{\Gamma(n+1)}
\;=\;
\Bigl(1+\frac{\mu}{n}\Bigr)\frac{\Gamma(n+\mu)}{\Gamma(n)},
\]
show that the linear part of the conditional mean is exactly cancelled by
the Gamma prefactor. The inhomogeneous terms in \eqref{eq:xy-cond} cancel
against the speed centering $n(\nu_1\pm r\nu_2)$ by the fixed-point
relations recorded after \eqref{eq:xy-cond}. The stochastic increments are
the raw innovations of
Lemma~\ref{lem:cond-var} rescaled by the next Gamma weight:
\begin{equation}
\label{eq:N-incr}
N_{n+1}^{+}-N_n^{+}
\;=\;
\frac{\Gamma(n+1)}{\Gamma(n+1+\lambda)}\,\varepsilon_{n+1}^{(x)}
\;=\;
\frac{\varepsilon_{n+1}^{(x)}}{a_{n+1}(\lambda)},
\end{equation}
and likewise
$N_{n+1}^{-}-N_n^{-}=\Gamma(n+1)/\Gamma(n+1-\lambda)\,\varepsilon_{n+1}^{(y)}$.
Stirling's formula yields
$\Gamma(n)/\Gamma(n\pm\lambda)\sim n^{\mp\lambda}$, so
$a_n(\pm\lambda)\sim n^{\pm\lambda}$.

In the diffusive window $|\lambda|<1/2$, both prefactors remain regularly
varying of indices $\mp\lambda\in(-1/2,1/2)$, and
\[
\frac{S_n^{(1)}-n\nu_1}{\sqrt{n}}
\;=\;
\frac{N_n^{+}}{2}\,n^{\lambda-1/2}
+\frac{N_n^{-}}{2}\,n^{-\lambda-1/2}
+o_{\mathbb{P}}(1).
\]
Write $N_n^{\pm}$ as the sum of their increments \eqref{eq:N-incr}. The
centred position is then the martingale-difference array
\begin{equation}
\label{eq:array-unified}
\begin{aligned}
\frac{S_n^{(1)}-n\nu_1}{\sqrt{n}}
&\;=\;
\sum_{j=1}^{n-1} X_{n,j}+o_{\mathbb{P}}(1),\\
X_{n,j}
&\;=\;
\frac1{2\sqrt{n}}
\Biggl(
\frac{a_n(\lambda)}{a_{j+1}(\lambda)}\,\varepsilon_{j+1}^{(x)}
+\frac{a_n(-\lambda)}{a_{j+1}(-\lambda)}\,\varepsilon_{j+1}^{(y)}
\Biggr).
\end{aligned}
\end{equation}
Lemma~\ref{lem:cond-var} gives
$\E[(\varepsilon_{j+1}^{(x)})^2\mid\F_j]\to L_x$,
$\E[(\varepsilon_{j+1}^{(y)})^2\mid\F_j]\to L_y$ and
$\E[\varepsilon_{j+1}^{(x)}\varepsilon_{j+1}^{(y)}\mid\F_j]\to L_{xy}$.
Since $a_n(\mu)\sim n^{\mu}$,
\[
\frac{a_n(\lambda)^2}{n}\sum_{j<n}a_{j+1}(\lambda)^{-2}
\;\longrightarrow\;
\frac1{1-2\lambda},
\qquad
\frac{a_n(-\lambda)^2}{n}\sum_{j<n}a_{j+1}(-\lambda)^{-2}
\;\longrightarrow\;
\frac1{1+2\lambda},
\]
while the cross kernel tends to $1$. Therefore the predictable quadratic
variation of \eqref{eq:array-unified} converges almost surely to
$\Lambda_1$. For Lindeberg, \eqref{eq:dmax} yields
$d_n^{(i)}(k)=O_{\mathbb{P}}(\log n)$, hence
$\varepsilon_{j+1}^{(x)},\varepsilon_{j+1}^{(y)}=O_{\mathbb{P}}(\sqrt{\log n})$
as in Theorem~\ref{thm:onesided}, and
$\max_j|X_{n,j}|=O_{\mathbb{P}}(n^{-1/2+|\lambda|}(\log n)^{1/2})\to 0$
in the window $|\lambda|<1/2$. The indicators
$\ind_{\{|X_{n,j}|\geq\varepsilon\}}$ vanish for large $n$ on an event
of probability tending to one, so the Lindeberg sum tends to zero. The
martingale CLT \cite[Corollary~3.1]{hallHeyde1980} yields (i).

In the critical window $\lambda=1/2$, one has
$a_n(1/2)\sim n^{1/2}$ and
$\sum_{j\leq n}a_{j+1}(1/2)^{-2}\sim\log n$. The $x$-coordinate,
normalised by $\sqrt{n\log n}$, produces the variance $L_x/4$, while
the $y$-coordinate remains of order $\sqrt{n}$. If instead
$\lambda=-1/2$, the same computation with $a_n(-1/2)$ gives the extra
logarithmic factor on the $y$-coordinate and the variance $L_y/4$.
This is (ii).

In the superdiffusive window $\lambda\in(1/2,1)$, the quadratic variation
of $N_n^{+}$ converges (the general term is of order $n^{-2\lambda}$
with $2\lambda>1$), so $N_n^{+}$ converges almost surely and in
$L^2$ to a non-degenerate limit $N_\infty^{+}$. Consequently
\[
\frac{\widetilde{x}_n}{n^{\lambda}}
\;\asconv\;
W_x
\]
for a non-degenerate $W_x$, while $\widetilde{y}_n/n^{\lambda}\to 0$.
Recovering $S_n^{(1)}-n\nu_1=(\widetilde{x}_n+\widetilde{y}_n)/2$
gives the almost-sure limit in (iii), with $W=W_x/2$. The Gaussian
fluctuations are obtained exactly as in
\cite[Theorem~1.3]{aguechQin2025}: the martingale array has two pieces,
namely the tail $N_\infty^{+}-N_n^{+}$ of the dominant coordinate
(quadratic variation of order $n^{1-2\lambda}$, contribution
$L_x/(4(2\lambda-1))$ after the normalisation $n^{\lambda-1/2}$) and
the decaying coordinate $\widetilde{y}_n/n^{\lambda}$ (contribution
$L_y/(4(2\lambda+1))$). Adding these yields \eqref{eq:sigma-s}. If
$\lambda\in(-1,-1/2)$, the same computation with $N_n^{-}$ in place of
$N_n^{+}$ exchanges $L_x$ and $L_y$. The positivity of
$\sigma_s^2$ follows from $L_x>0$ or $L_y>0$, which holds as soon as
at least one innovation variance is positive or $\beta_1+\beta_2<2$.
The case $|\lambda|=1$ reduces to
\cite[Theorem~1.3]{aguechQin2025}.
\end{proof}

When $\alpha_1\alpha_2<0$, the eigenvalue $\lambda_{\alpha,\beta}$ is
purely imaginary. The interaction is oscillatory rather than amplifying, and
the analysis, based on a truncation of the complex multiplicative weights,
parallels \cite[Theorem~1.4]{aguechQin2025}. The system remains diffusive.

\begin{theorem}
\label{thm:repulsive}
If $\alpha_1\alpha_2<0$, then, with $\nu_1$ as in Theorem~\ref{thm:lln},
\[
\frac{S_n^{(1)}-n\nu_1}{\sqrt{n}}
\;\law\;
\mathcal{N}(0,\Lambda_1),
\]
where $\Lambda_1$ is given by \eqref{eq:Lambda1} evaluated at the
purely imaginary parameter $\lambda_{\alpha,\beta}$. The resulting
variance is real, as recorded in the next paragraph. The same statement
holds for $S_n^{(2)}$ after exchanging the indices.
\end{theorem}

\begin{proof}
Write $\lambda_{\alpha,\beta}=\mathrm{i}\theta$ with
$\theta=\sgn(\alpha_2)\sqrt{-\alpha_1\alpha_2(1-\beta_1)(1-\beta_2)}\in\R$.
The Pochhammer identities remain valid by analytic continuation, and
\eqref{eq:Cpm} gives the explicit values
\[
C_+(\mathrm{i}\theta)
\;=\;
\frac{(1+\mathrm{i}\theta)^2}{1+2\mathrm{i}\theta},
\qquad
C_-(\mathrm{i}\theta)
\;=\;
\frac{(1-\mathrm{i}\theta)^2}{1-2\mathrm{i}\theta}
\;=\;
\overline{C_+(\mathrm{i}\theta)},
\qquad
C_\pm(\mathrm{i}\theta)
\;=\;
1+\theta^2\in\R.
\]
In particular $1\pm 2\lambda_{\alpha,\beta}=1\pm 2\mathrm{i}\theta$ never
vanish, so both walkers stay in the diffusive window. The ratio
$r_{\alpha,\beta}$ is purely imaginary, so $r^2<0$; the simplified
formulae of Lemma~\ref{lem:cond-var} nevertheless keep $L_x=L_y$ and
$L_{xy}$ real. 
Since $L_x\in\R$ , one has $\overline{L_x}=L_x$,using \eqref{eq:Lambda1}, we obtain
\[
\Lambda_1
\;=\;
\frac14
\Biggl(
\frac{L_x}{1-2\mathrm{i}\theta}
+\frac{L_x}{1+2\mathrm{i}\theta}
+2\,L_{xy}
\Biggr)
\;=\;
\frac14
\Biggl(
\frac{2L_x}{1+4\theta^2}
+2\,L_{xy}
\Biggr)
\;\in\;
\R.
\]
The Gamma weights $a_n(\pm\mathrm{i}\theta)$ remain of modulus
$1+O((\log n)/n)$, so the triangular array \eqref{eq:array-unified} is still
well-defined and its predictable quadratic variation converges to this
real $\Lambda_1$. Lindeberg's condition is unchanged. The truncation
that passes from complex multiplicative weights to real coordinates is
that of \cite[Theorem~1.4]{aguechQin2025}.
\end{proof}

\begin{remark}
\label{rem:consistency}
Sending $\beta_1,\beta_2\to 0$ in Theorems~\ref{thm:unified} and
\ref{thm:repulsive} recovers the phase diagram and, up to the explicit
algebraic form of the variances, the limit theorems of
\cite{aguechQin2025}. Sending $\beta_1,\beta_2\to 1$ kills the interaction
and yields two independent classical CLTs: then $\lambda_{\alpha,\beta}=0$,
$\nu_i=\mu_i$, $a_i=m_{2,i}$ and
$\Lambda_1=\sigma_1^2$ (the $r^2$ terms in $L_x$ and $L_{xy}$
cancel). The formulae for $\Lambda_1$, $a_1$ and $a_2$ connect these
two limiting cases.
\end{remark}

\section{Concluding remarks}
\label{sec:conclusion}

The two-elephant walk with innovation is a minimal model in which long-range
memory, social imitation and exogenous noise coexist. The analysis shows that
this coexistence is compatible with a clean phase diagram. In the attractive
case $\alpha_1\alpha_2>0$, the phase transition of the closed model
persists, with the reinforcement intensities replaced by their thinned
counterparts $\alpha_i(1-\beta_i)$. When $\alpha_1\alpha_2<0$, the
interaction remains repulsive and both walkers stay diffusive. When
$\beta_1=\beta_2=0$, the model and the asymptotic results reduce to those
of \cite{aguechQin2025}: the effective memory $\lambda_{\alpha,\beta}$
becomes $\lambda_\alpha$, the second-moment limits are $a_1=a_2=1$, and
the Gaussian variances $\Lambda_1$ and $\sigma_s^2$ recover
\cite[(31) and Theorem~1.3]{aguechQin2025}. When $\beta_1=\beta_2=1$, the
interaction disappears and one is left with two independent classical walks,
centred at $n\mu_i$ with variances $\sigma_i^2$. In the one-sided
heavy-tailed regime of Theorem~\ref{thm:stable-levy}, the same genealogical
structure produces the stable limit $Z_{U_1}+\widehat{Z}_{U_2}$, obtained by evaluating two independent stable L\'evy
processes $Z$ and $\widehat{Z}\stackrel{d}{=}-Z$ at the deterministic
operational times $U_1$ and $U_2$ that aggregate the positive contributions
(innovations included) and the negative reinforced contributions,
respectively.

The construction is deliberately simple, and several hypotheses limit its
scope. Innovation rates and reinforcement parameters are constant in time;
the memory is uniform on the whole past, so the underlying genealogy is a
(thinned) random recursive tree rather than a time-inhomogeneous or
preferential-attachment tree; only two walkers interact, and the innovation
sequences are i.i.d.\ and independent of that tree. Even within this
framework, some questions remain open. In the one-sided Gaussian regime,
Theorem~\ref{thm:onesided} gives the LIL rate
$O(\sqrt{(\log\log n)/n})$ for $S_n^{(1)}/n$, but not the exact
limsup constant, which would require controlling the dependence between
the compensated martingale $M_n$ and the partner's weighted sum. In the
two-sided superdiffusive window the law of the limit $W$ is not
identified, beyond non-degeneracy and the fluctuation variance
\eqref{eq:sigma-s}. The stable analysis of Section~\ref{sec:stable} is
one-sided; a two-sided heavy-tailed limit, with both walkers in the domain
of attraction of a stable law, is not treated here.

These restrictions also indicate natural applications and extensions. The
model is a caricature of social learning with occasional private signals,
and it may be of use in statistical physics of memory, in simple models of
opinion or herding, and in other two-agent systems where imitation competes
with exogenous noise. On the mathematical side, a first extension is a
functional invariance principle, both in the Gaussian windows
(Donsker-type theorems towards Brownian motion in the
diffusive and critical windows, with the $\sqrt{n\log n}$ normalisation
in the critical case) and in the stable
window (convergence towards the process
$t\mapsto Z_{tU_1}+\widehat{Z}_{tU_2}$, with the same deterministic
operational times as in Theorem~\ref{thm:stable-levy}). A second one is the many-walker system organised by a
directed graph of who imitates whom, in the spirit of
\cite{das2024graph}, with walker-dependent innovation rates. A third
one is a quenched analysis of the operational times $U_1,U_2$, which
would give access to conditional limit theorems given the genealogical
tree. We believe that the representation \eqref{eq:decomp} and the
martingale coordinates \eqref{eq:xy-coord} provide a convenient starting
point for each of these directions.

\bibliographystyle{plainnat}
\bibliography{references}

\end{document}